\documentclass{nm}

\renewcommand\thisnumber{x}
\renewcommand\thisyear{2026}
\renewcommand\thismonth{x}
\renewcommand\thisvolume{xx}
\renewcommand\doi{10.4208/nmtma.  }
\usepackage{charter}
\usepackage{mathrsfs}
\usepackage{booktabs}
\usepackage{multirow}
\allowdisplaybreaks[4]
\usepackage{bm}
\usepackage{color}
\usepackage{exscale}
\usepackage{relsize}
\usepackage{wrapfig}%(P227)
\usepackage{multicol}
\usepackage{verbatim}
\usepackage{float}
\usepackage{enumitem}
\usepackage{placeins}
\newcommand{\R}{\mathbb{R}}
\newcommand{\eps}{\varepsilon}

\newcommand{\dd}{\,\mathrm{d}}
\newcommand{\grad}{\nabla}

\newcommand{\norm}[1]{\left\lVert #1\right\rVert}

\newcommand{\avZ}[1]{\frac{1}{|Z|}\int_Z #1\,\dd Z}
\newcommand{\avY}[1]{\frac{1}{|Y|}\int_Y #1\,\dd Y}

\begin{document}

\markboth{}{}
\title[Optimization-free high-order three-scale PIRaNN]{Optimization-free high-order three-scale randomized neural network method for dynamic heat conduction simulation of hierarchically composite structures}

\author[H. Dong et al.]{%
Hao Dong\affil{1}\comma\corrauth,\ 
Hang Yang\affil{1},\ 
Jiale Linghu\affil{1},\ 
Fei Wang\affil{2},\ 
Yufeng Nie\affil{3},\ 
Junzhi Cui\affil{4}}

\address{
\affilnum{1}School of Mathematics and Statistics, Xidian University,\\
Xi'an 710071, PR China \\
\affilnum{2}School of Mathematics and Statistics, Xi'an Jiaotong University,\\
Xi'an 710049, PR China \\
\affilnum{3}School of Mathematics and Statistics, Northwestern Polytechnical University,\\
Xi'an 710129, PR China \\
\affilnum{4}Academy of Mathematics and Systems Science, Chinese Academy of Sciences,\\
Beijing 100190, PR China \\[2ex]
\rm Received   ; Accepted (in revised version)}

\emails{\raggedright
{\tt donghao@mail.nwpu.edu.cn} (Hao Dong),
{\tt 25071213208@stu.xidian.edu.cn} (Hang Yang),
{\tt mathlhjl@163.com} (Jiale Linghu),
{\tt feiwang.xjtu@xjtu.edu.cn} (Fei Wang),
{\tt yfnie@nwpu.edu.cn} (Yufeng Nie),
{\tt cjz@lsec.cc.ac.cn} (Junzhi Cui)}

\begin{abstract}
Accurate and efficient simulation of heat conduction in hierarchically composite structures remains a considerable challenge: traditional deep neural network solvers suffer from prohibitive computational cost and the frequency principle for highly oscillatory multi-scale fields. This paper proposes a high-order three-scale physics-informed randomized neural network (HOTS-PIRaNN) framework for such problems. It combines the advantages of high-order three-scale modeling and randomized neural networks: optimization-free, mesh-free, high accuracy, high efficiency, and space-time integration. HOTS-PIRaNN decomposes the three-scale problem into a macroscopic homogenized problem with equivalent coefficients and low- and high-order auxiliary cell problems at the mesoscopic and microscopic scales, thereby overcoming the full-scale complexity when handling multiple scales. New physical constraints based on the macro-meso-micro representation of hierarchical composites are constructed as physical losses. Differential-form space-time PIRaNN and integral-form PIRaNN solve the macroscopic problem and the high-contrast mesoscopic and microscopic cell problems, respectively. The learned macroscopic temperature and cell functions are assembled into a high-order three-scale neural network solution. Under suitable regularity and scale-separation assumptions, an explicit error estimate is preliminarily derived. Numerical experiments compare HOTS-PIRaNN with the finite element method and multi-scale methods for hierarchical composites, demonstrating better accuracy and efficiency and potential for large-scale heat conduction simulation of complex composite materials.
\end{abstract}


\maketitle

\section{Introduction}

\begin{figure}[t]
  \centering
  \includegraphics[width=0.92\linewidth,keepaspectratio]{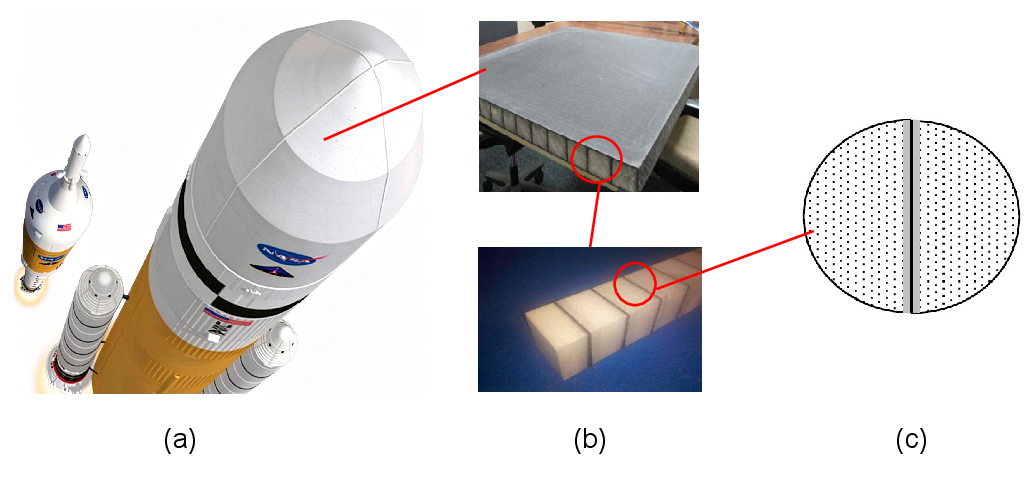}
  \caption{Schematic of the multi-scale composite structure: (a) macroscopic spacecraft thermal protection shell system; (b) mesoscopic unit array; (c) microscopic material details (adapted from \cite{roth2010nde})}
  \label{fig:multiscale_structure}
\end{figure}

In recent years, composite materials with hierarchical configurations have been widely used in aerospace thermal protection, electronic packaging, and energy systems owing to their excellent thermal insulation, high-temperature resistance, and tailorable thermal properties \cite{ZHANG20201503,HUANG2026129165}. Such composites are typically heterogeneous and possess multiple separated spatial scales, such as fine pores, reinforcing phases, and their internal constituents, as shown in Fig.~\ref{fig:multiscale_structure}, so that the thermal properties often vary rapidly with the spatial position and exhibit strong discontinuity and high contrast across the phase interfaces \cite{YANG2024101848}. Therefore, accurate and efficient simulation of transient heat conduction in these composite structures is of great significance for thermal management design, life assessment, and structural optimization in practical engineering \cite{wang2024thermal}. However, direct full-scale finite element simulation of the original multi-scale problem requires meshes that resolve the structures at all spatial scales, which often leads to a dramatic increase in the computational cost; moreover, when the material parameters of different constituents differ substantially, the ill-conditioning of the discrete system is further aggravated, and the efficiency and stability of traditional numerical methods face severe challenges.

To overcome these difficulties, a variety of multi-scale computational methods have been developed, including the asymptotic homogenization method (AHM) \cite{papanicolaou1978asymptotic}, the heterogeneous multi-scale method (HMM) \cite{abdulle2012heterogeneous,weinan2005analysis}, the numerical homogenization method (NHM) \cite{engquist2008asymptotic}, the multi-scale finite element method (MsFEM) \cite{hou1997multiscale,efendiev2013generalized}, and the variational multi-scale method (VMS) \cite{hughes1998variational}. These methods exploit the information at the mesoscopic scale and provide approximate solutions with reasonable accuracy at a cost far lower than that of direct finite element simulation. It should be noted that, although the classical first-order asymptotic homogenization method possesses a reasonable order of approximation in the integral sense, numerical computations show that the first-order two-scale solution cannot accurately capture the mesoscopic oscillation information of composite materials and may hardly satisfy the accuracy requirements in engineering applications \cite{li2016second,dong2017second}. To this end, Cui et al. systematically developed a class of high-order multi-scale methods, which significantly enhance the capability of capturing mesoscopic oscillation information, and improve the numerical accuracy by introducing high-order auxiliary cell functions and the corresponding high-order correction terms \cite{li2016second,dong2017second}. On this basis, Dong et al. further extended this framework to composite materials with multiple spatial scales \cite{dong2020high,dong2021high,dong2026higher} and established a high-order three-scale asymptotic model with the corresponding numerical algorithm for transient heat conduction problems \cite{dong2025hotsa}. However, the aforementioned multi-scale methods generally still rely on mesh discretization, and their numerical accuracy is sensitive to the mesh quality. In addition, repeated computations require the repeated assembly and computation of large-scale algebraic systems. These deficiencies motivate researchers to further explore efficient mesh-free machine learning-based numerical solvers.

Physics-informed neural networks (PINNs) have emerged as a mesh-free paradigm for the numerical solution of partial differential equations (PDEs): by using automatic differentiation, the residuals of the governing equation together with the boundary and initial conditions are embedded into the loss function, so that an approximate solution can be obtained directly without constructing a mesh \cite{raissi2019physics,karniadakis2021physics}. The deep Galerkin method (DGM) is another residual-based approach, which approximates the unknown solution by a deep network and minimizes the equation residual in the least-squares sense at randomly sampled points in the domain, thereby enabling the treatment of high-dimensional and complex-domain problems \cite{sirignano2018dgm}. For problems with a variational structure, the deep Ritz method reformulates the solution of the PDE as the minimization of the corresponding energy functional and treats the boundary conditions through a boundary residual penalty term \cite{yu2018deep}; the variational physics-informed neural network (VPINN), in contrast, is based on a Petrov-Galerkin formulation, using neural networks as trial functions and Legendre polynomials or other basis functions as test functions, and constructs the loss function from the integral-form residual \cite{kharazmi2019variational}. To solve time-dependent problems on complex computational domains, Jagtap and Karniadakis proposed the extended physics-informed neural network (XPINN), which partitions the space-time computational domain into several subdomains, trains separate subnetworks, and couples the solutions of adjacent subdomains through interface conditions \cite{jagtap2020extended,jagtap2022physics}. Another class of neural solvers is built upon randomized neural networks. The extreme learning machine (ELM), proposed by Huang et al., is a single-hidden-layer feedforward neural network learning algorithm in which the hidden-layer parameters are randomly generated and fixed, and only the output-layer weights are determined by linear least squares, so that the training of the network is converted into a least-squares problem \cite{huang2006extreme}. This idea has been exploited to develop several PDE solvers: local extreme learning machines combined with domain decomposition solve linear and nonlinear problems \cite{dong2021local}; the physics-informed extreme learning machine (PIELM) uses fixed random features to assemble the equation and boundary residuals at collocation points and directly solves the resulting linear system \cite{dwivedi2020physics}; and the randomized neural network with Petrov-Galerkin methods (RNN-PG) allows flexible choices of test functions, such as finite element basis functions, polynomials, or even neural networks, and assembles the linear system from the weak form. Moreover, in its space-time formulation, the initial condition is treated as a boundary condition, which allows linear time-dependent problems to be solved without iteration \cite{shang2023rnnpg}. Despite the large number of machine learning methods developed for solving PDEs, directly learning the full-scale solution with neural networks often yields unsatisfactory results for problems with strong multi-scale characteristics. On the one hand, owing to the frequency principle, the decrease of the loss during the training of deep networks is dominated by low-frequency components, so that the low-frequency part of the target function is fitted first while the convergence of high-frequency components lags notably behind \cite{xu2019training,xu2021deep}. As a result, the strong oscillations induced by small-scale heterogeneities are difficult to learn sufficiently. On the other hand, the macro, meso and micro scales of hierarchical composites are widely separated, and directly approximating the full-scale field requires the network to represent the macroscopic low-frequency trend and the local high-frequency oscillations simultaneously; consequently, the number of collocation points and the training cost grow rapidly when the information at the finest scale must be preserved.

For predicting the equivalent thermal properties of nonlinear heat conduction materials with random hierarchical configurations, Linghu et al.\ proposed a self-optimization wavelet-learning method, which combines stochastic three-scale homogenization, wavelet dimension reduction, neural networks and intelligent optimization algorithms, and established a data-driven predictive model from microstructural features to the macroscopic equivalent nonlinear thermal conductivity \cite{linghu2024self}. Although such methods can efficiently provide the macroscopic equivalent thermal properties, the equivalent properties alone are usually insufficient for the thermal analysis and failure evaluation inside the structures, and full-scale solvers that compute the local temperature field and its microscopic oscillations are still required. To achieve full-scale simulation and alleviate the difficulty of learning high-frequency components caused by the frequency principle, multi-scale network architectures such as the MscaleDNN have been developed, in which different frequency ranges are represented separately through subnetworks or scale transformations so that the low- and high-frequency components are captured by different branches \cite{liu2020MscaleDNN,li2020AMscaleDNN}. Leung et al.\ embedded the homogenization idea into PINNs and proposed the neural homogenization-based PINN (NH-PINN), which replaces the strongly oscillatory original problem by a homogenized equation and thereby reduces the difficulty of directly learning the full-scale field \cite{leung2022nh}. Since the material properties of composites are discontinuous at phase interfaces, Jiang et al.\ approximated the discontinuous properties by continuous functions and combined the periodic homogenization framework with PINNs to construct a physically informed deep homogenization neural network (DHN) for predicting the temperature field and temperature gradient of unidirectional multiphase/multi-inclusion composites \cite{jiang2023physically}. Nevertheless, that work mainly considered composites with a relatively low contrast ratio of about 4:1, and higher-contrast cases were not explored. Linghu et al.\ further combined high-order multi-scale methods with the deep Ritz method, PINNs and randomized neural networks, respectively, and proposed mesh-free high-order multi-scale computational frameworks for composite materials \cite{linghu2025homsdrm,linghu2025homspinn,linghu2025mms}. In these frameworks, the high-order multi-scale asymptotic analysis first decomposes the original problem into a macroscopic homogenized equation together with low- and high-order cell equations; the subproblems are then solved separately by neural networks and assembled into a high-order multi-scale approximation by automatic differentiation. Overall, the multi-scale methods combined with neural networks so far either aim at predicting macroscopic equivalent properties, or are limited to continuous coefficients and low-contrast materials, or are established on high-order two-scale decompositions. In practical engineering, hierarchical composites with three well-separated spatial scales, i.e., the macro, meso and micro levels, and with strongly discontinuous high-contrast material coefficients are widely used, and efficient and high-accuracy simulation of these high-contrast and strongly oscillatory problems is clearly needed. It is therefore of considerable significance to develop machine learning methods capable of solving such problems.

To this end, we propose a high-order three-scale physics-informed randomized neural network (HOTS-PIRaNN) method for the transient heat conduction simulation in hierarchical composite structures with strongly discontinuous, highly oscillatory and high-contrast material parameters. The main contributions of this paper are summarized as follows.
\begin{itemize}[topsep=4pt, itemsep=2pt, parsep=0pt, partopsep=0pt]
  \item A HOTS-PIRaNN method is developed, in which the macroscopic homogenized problem is solved by a differential-form space-time PIRaNN, while the mesoscopic and microscopic cell problems with discontinuous and high-contrast coefficients are solved by an integral-form PIRaNN.
  \item An efficient two-stage offline-online algorithm is designed, so that auxiliary cell functions and homogenized coefficients computed in the offline stage can be directly reused in spatiotemporal heat conduction simulation at online stage.
  \item Under the suitable regularity and scale-separation assumptions, an explicit error estimate of the proposed HOTS-PIRaNN method is derived.
\end{itemize}

The remainder of this work is organized as follows. Section 2 formulates the high-order three-scale asymptotic model for heat conduction problem of hierarchically three-scale composite structures. Section 3 establishes the HOTS-PIRaNN method with new physical constraints at macro-, meso- and micro-scales, and Section 4 presents the efficient two-stage offline-online algorithm in detail. Section 5 provides an error estimate for the proposed HOTS-PIRaNN method, Section 6 reports numerical experiments including 2D and 3D composite structures to validate the effectiveness and robustness of the HOTS-PIRaNN. Finally, the conclusion and outlook of this study are given in Section 7.

\section{High-order three-scale asymptotic model and physics-informed constraints}
\label{sec:model}
\subsection{Setting of heat conduction problem in hierarchically composite structures}
Let $\Omega\subset\R^d$ ($d=2$ or $3$) be a bounded convex domain, then transient heat conduction problem of hierarchically composite structures is defined as below.
\begin{equation}
\left\{ \begin{aligned}
  &\rho^{\eps_1\eps_2}(\bm{x}) c^{\eps_1\eps_2}(\bm{x})\frac{\partial u^{\eps_1\eps_2}}{\partial t}
  -\frac{\partial}{\partial x_i}
  \left(a^{\eps_1\eps_2}_{ij}(\bm{x})\frac{\partial u^{\eps_1\eps_2}}{\partial x_j}\right)
  =f(\bm{x},t), && (\bm{x},t)\in\Omega\times(0,T],\\
  &u^{\eps_1\eps_2}(\bm{x},t)=g(\bm{x},t), && (\bm{x},t)\in\Gamma_D\times(0,T],\\
  &a^{\eps_1\eps_2}_{ij}(\bm{x})\frac{\partial u^{\eps_1\eps_2}}{\partial x_j}n_i
  =q(\bm{x},t), && (\bm{x},t)\in\Gamma_N\times(0,T],\\
  &u^{\eps_1\eps_2}(\bm{x},0)=\bar u(\bm{x}), && \bm{x}\in\Omega,
\end{aligned}\right.
\label{eq:linear_original}
\end{equation}
  where $\rho^{\eps_1\eps_2}(\bm{x})$ is the mass density, $c^{\eps_1\eps_2}(\bm{x})$ is the specific heat, and $a_{ij}^{\eps_1\eps_2}(\bm{x})$ is the second-order thermal conductivity tensor. The hierarchically composite structures are composed of periodic mesoscopic unit cells. A representative mesoscopic unit cell (Me-UC), with characteristic size $\eps_1$, is denoted by $Y$. Each Me-UC consists of periodic microscopic unit cells, and a representative microscopic unit cell (Mi-UC) with characteristic size $\eps_2$ is denoted by $Z$. The boundary of the composite structure is denoted by $\partial\Omega=\Gamma_D\cup\Gamma_N$. Moreover, let $T>0$ be the final time. The objective of this study is to determine the unknown function $u^{\eps_1\eps_2}(\bm{x},t)$. In order to streamline the notation, throughout the paper, repeated indices are summed over by Einstein summation convention.

In this study, the following assumptions are presented for subsequent theoretical analysis and method establishment.
\begin{enumerate}
	\item[(A$_1$)]
	 Denote mesoscopic coordinates $\bm{y}$ of Me-UC $Y=(0,1)^d$ as $\displaystyle\bm{y}=\frac{\bm{x}}{\eps_1}$ and microscopic coordinates $\bm{z}$ of Mi-UC $Z=(0,1)^d$ as $\displaystyle\bm{z}=\frac{\bm{x}}{\eps_2}=\frac{\eps_1 \bm{y}}{\eps_2}$, where $0<\eps_2\ll \eps_1\ll 1$ and $\displaystyle\xi=\frac{\eps_2}{\eps_1}\ll 1$.
	\item[(A$_2$)]
	Function $a_{ij}^{\eps_1\eps_2}(\bm{x})=a_{ij}^{\eps_1\eps_2}(\bm{y},\bm{z})$ is symmetric and uniformly elliptic, and there exist two constants $0 < \alpha  \le \beta$ such that,
	\begin{displaymath}
		\begin{aligned}
			&a_{ij}^{\eps_1\eps_2}= a_{ji}^{\eps_1\eps_2},\;\alpha {\eta _{i}}{\eta _{i}} \le a_{ij}^{\eps_1\eps_2} (\bm{x}){\eta _{i}}{\eta _{j}} \le \beta {\eta _{i}}{\eta _{i}},
		\end{aligned}
	\end{displaymath}
	for an arbitrary vector $\bm{\eta}=(\eta_1,\cdots,\eta_d) \in \mathbb{R}^{d}$.
\item[(A$_3$)]
${\rho ^{{\eps_1\eps_2}}}({\bm{x}})$, ${c^{{\eps_1\eps_2}}}( {\bm{x}})$ and ${a_{ij}^{{\eps_1\eps_2}}}( {{\bm{x}}})$ represent scalar functions belonging to $L^\infty (\Omega)$, and there are constants $\underline\rho^0$, $\overline\rho$, $\underline c^0$ and $\overline c$ such that
	\begin{displaymath}
		0<\underline\rho^0\leq {\rho^{{\eps_1\eps_2}}}({\bm{x}})\leq\overline\rho,\;\;0<\underline c^0\leq {c^{{\eps_1\eps_2}}}( {\bm{x}})\leq\overline c.
	\end{displaymath}
	\item[(A$_4$)]
	$f(\bm{x},t)\in L^{2}(\Omega\times(0,T)),\;g(\bm{x},t)\in L^2(0,T;H^1(\Omega)),\;q(\bm{x},t)\in L^{2}(\Omega\times(0,T)),\;\bar u(\bm{x})\in H^1(\Omega)$.
\end{enumerate}

\subsection{Physics-informed high-order three-scale asymptotic model}
To overcome the limitations imposed by prohibitive computational cost and the frequency principle in multi-scale neural network simulations, the high-order three-scale method is employed to transform the complicated three-scale problem (1), into a set of novel solvable physics-informed constraint problems for hierarchically composite structures at micro-, meso- and macro-scales. This transformation significantly enhances the viability of deep learning simulation of hierarchically composite structures.

Based on the coordinate relationships among the macro-, meso-, and micro-scales, the following macro-meso and meso-
micro chain rules are defined for a three-scale function $\Phi^{\eps_1\eps_2}(\bm{x},t)=\Phi^{\eps_2}(\bm{x},\bm{y},t)=\Phi(\bm{x},\bm{y},\bm{z},t)$
\begin{align}
  \frac{\partial \Phi^{\eps_1\eps_2}(\bm{x},t)}{\partial x_i}
  &=
  \frac{\partial\Phi^{\eps_2}(\bm{x},\bm{y},t)}{\partial x_i}
  +\eps_1^{-1}\frac{\partial\Phi^{\eps_2}(\bm{x},\bm{y},t)}{\partial y_i},
  \label{eq:macro_meso_chain}\\
  \frac{\partial \Phi^{\eps_2}(\bm{x},\bm{y},t)}{\partial y_i}
  &=
  \frac{\partial\Phi(\bm{x},\bm{y},\bm{z},t)}{\partial y_i}
  +\xi^{-1}\frac{\partial\Phi(\bm{x},\bm{y},\bm{z},t)}{\partial z_i},
  \label{eq:meso_micro_chain}
\end{align}
and the full macro-meso-micro chain rule is
\begin{equation}
  \frac{\partial \Phi^{\eps_1\eps_2}(\bm{x},t)}{\partial x_i}
  =\frac{\partial\Phi(\bm{x},\bm{y},\bm{z},t)}{\partial x_i}
  +\eps_1^{-1}\frac{\partial\Phi(\bm{x},\bm{y},\bm{z},t)}{\partial y_i}
  +\eps_2^{-1}\frac{\partial\Phi(\bm{x},\bm{y},\bm{z},t)}{\partial z_i}.
  \label{eq:full_chain}
\end{equation}

Subsequently, inspired by the high-order three-scale asymptotic analysis and modeling in references \cite{dong2020high,dong2021high,dong2026higher,dong2025hotsa}, the three-scale asymptotic expansion formula for three-scale heat conduction problem (1) is presented as below.
\begin{equation}
\begin{aligned}
u^{\eps_1\eps_2}(\bm{x},t)
&=u_0(\bm{x},\bm{y},\bm{z},t)+\eps_1u_1(\bm{x},\bm{y},\bm{z},t)
+\eps_2u_2(\bm{x},\bm{y},\bm{z},t)\\
&\qquad+\eps_1^2u_3(\bm{x},\bm{y},\bm{z},t)+\eps_1\eps_2u_4(\bm{x},\bm{y},\bm{z},t)+\eps_2^2u_5(\bm{x},\bm{y},\bm{z},t)\\
&\qquad+O(\eps_2^2).
\end{aligned}
\end{equation}
Furthermore, the detailed high-order three-scale asymptotic model for three-scale heat conduction problem (1) is derived as follows.
\begin{equation}
\begin{aligned}
u_{\text{HT}}^{\eps_1\eps_2}(\bm{x},t)&= u_0(\bm{x},t)+\eps_1\chi_p(\bm{y})\frac{\partial u_0(\bm{x},t)}{\partial x_p}\\
&+\eps_2\Big[P_k(\bm{y},\bm{z})\frac{\partial \chi_p(\bm{y})}{\partial y_k}+P_p(\bm{y},\bm{z})\Big]\frac{\partial u_0(\bm{x},t)}{\partial x_p}\\
&+\eps_1^2\Big[\chi_{pq}(\bm{y})\frac{\partial^2 u_0(\bm{x},t)}{\partial x_p\partial x_q}+\Gamma(\bm{y})\frac{\partial u_0(\bm{x},t)}{\partial t}\Big]\\
&+\eps_1\eps_2\Big[\big(P_k(\bm{y},\bm{z})\frac{\partial\chi_{pq}(\bm{y})}{\partial y_k}+P_p(\bm{y},\bm{z})\chi_q(\bm{y})\big)\frac{\partial^2u_0(\bm{x},t)}{\partial x_p\partial x_q}\\
&\qquad+P_k(\bm{y},\bm{z})\frac{\partial\Gamma(\bm{y})}{\partial y_k}\frac{\partial u_0(\bm{x},t)}{\partial t}\Big]\\
&+\eps_2^2\Big[P_{pq}(\bm{y},\bm{z})\frac{\partial^2u_0(\bm{x},t)}{\partial x_p\partial x_q}\\
&\qquad+P_{pq}(\bm{y},\bm{z})\big(\frac{\partial\chi_s(\bm{y})}{\partial y_q}\frac{\partial^2u_0(\bm{x},t)}{\partial x_p\partial x_s}+\frac{\partial\chi_s(\bm{y})}{\partial y_p}\frac{\partial^2u_0(\bm{x},t)}{\partial x_q\partial x_s}\big)\\
&\qquad+P_{pq}(\bm{y},\bm{z})\frac{\partial^2\chi_{rs}(\bm{y})}{\partial y_p\partial y_q}\frac{\partial^2u_0(\bm{x},t)}{\partial x_r\partial x_s}\\
&\qquad+P_{pq}(\bm{y},\bm{z})\frac{\partial^2\Gamma(\bm{y})}{\partial y_p\partial y_q}\frac{\partial u_0(\bm{x},t)}{\partial t}\Big].
\label{eq:linear_hots}
\end{aligned}
\end{equation}
Then, the high-order three-scale approximation for heat flux is given as follows
\begin{equation}
  J^{\eps_1\eps_2}_{i,\text{HT}}(\bm{x},t)=-a_{ij}^{\eps_1\eps_2}(\bm{x})\frac{\partial u^{\eps_1\eps_2}_{\text{HT}}(\bm{x},t)}{\partial x_j}.
  \label{eq:hots_flux}
\end{equation}

Next, the detailed definitions of microscopic cell functions $P_p(\bm{y},\bm{z})$ and $P_{pq}(\bm{y},\bm{z})$, and mesoscopic cell functions $\chi_p(\bm{y})$, $\chi_{pq}(\bm{y})$ and $\Gamma(\bm{y})$, and macroscopic homogenized solution $u_0(\bm{x},t)$ are presented. And also, the detailed physics-informed constraints are established based on the above-mentioned high-order three-scale asymptotic model.
\subsubsection{Microscopic cell problems and physics-informed constraints}
\label{subsec:micro}

The lower-order microscopic cell function $P_p(\bm{y},\bm{z})$, $p=1,\cdots,d$, is determined by solving the following microscopic cell problem.
\begin{equation}
\left\{
\begin{aligned}
&-\frac{\partial}{\partial z_i}
\left[
a_{ij}(\bm{y},\bm{z})
\Big(\delta_{jp}+\frac{\partial P_p(\bm{y},\bm{z})}{\partial z_j}\Big)
\right]=0,
&&\bm{z}\in Z,\\
&\frac{1}{|Z|}\int_ZP_p(\bm{y},\bm{z})\,d\bm{z}=0,
&&P_p\ \text{is }Z\text{-periodic}.
\end{aligned}
\right.
\label{eq:micro_first}
\end{equation}
%Equivalently, its weak form is defined as
%\begin{equation}
%  \int_Z
%  a_{ij}(\bm{y},\bm{z})
%  \Big(\delta_{jp}+\frac{\partial P_p(\bm{y},\bm{z})}{\partial z_j}\Big)
%  \frac{\partial v}{\partial z_i}\dd Z=0,
%  \qquad
%  v\in H^1_{\rm per}(Z)/\R .
%  \label{eq:micro_first_weak}
%\end{equation}
Furthermore, the mesoscopic effective material parameters are computed as
\begin{align}
  \bar a_{ij}(\bm{y})
  &=
  \avZ{
  a_{ip}(\bm{y},\bm{z})
  \Big(\delta_{pj}+\frac{\partial P_j(\bm{y},\bm{z})}{\partial z_p}\Big)
  },
  \label{eq:meso_effective_A}\\
  \bar m(\bm{y})&=\avZ{\rho(\bm{y},\bm{z})c(\bm{y},\bm{z})}.
  \label{eq:meso_effective_m}
\end{align}
To improve the ability to capture microscopic high-frequency oscillation information, high-order microscopic cell functions are introduced. The high-order microscopic cell function $P_{pq}(\bm{y},\bm{z})$, $q=1,\cdots,d$, satisfies the following auxiliary cell problem.
\begin{equation}
\left\{
\begin{aligned}
&-\frac{\partial}{\partial z_i}
\left[a_{ij}(\bm{y},\bm{z})\frac{\partial P_{pq}(\bm{y},\bm{z})}{\partial z_j}\right]
=
\bar a_{pq}(\bm{y})
-a_{pq}(\bm{y},\bm{z})\\
&\qquad
+a_{pj}(\bm{y},\bm{z})\frac{\partial P_q(\bm{y},\bm{z})}{\partial z_j}
+\frac{\partial}{\partial z_i}(a_{ip}(\bm{y},\bm{z})P_q(\bm{y},\bm{z})),
&&\bm{z}\in Z,\\
&\frac{1}{|Z|}\int_ZP_{pq}(\bm{y},\bm{z})\,d\bm{z}=0,
&&P_{pq}\ \text{is }Z\text{-periodic}.
\end{aligned}
\right.
\label{eq:micro_second_P}
\end{equation}

%After that, neural network $\widehat P_{{p}}(\bm{y},\bm{z};\bm{\theta}_2^*)$ for approximating $P_{{p}}(\bm{y},\bm{z})$ is determined by solving the following optimization problem. Furthermore, the neural network approximations of other microscopic unit cell functions are similar.
%\begin{equation}
%	\left\{\begin{aligned}
%		&\text{Find:}\;\widehat P_{{p}}(\bm{y},\bm{z};\bm{\theta}_2^*)\;\text{with}\;\bm{\theta}_2^*\in {\mathbb{R}^\mathcal{D}},\\
%		&\text{s.t.}\;\bm{\theta}_2^*=\mathop{\arg\min}\limits_{\bm{\theta}\in {\mathbb{R}^\mathcal{D}}}\Bigg\{\lambda_{G_2}\Big|\Big| \frac{\partial }{{\partial {y_i}}}\Big( {{ a_{ij}}(\bm{y},\bm{z})\frac{{\partial \widehat P_{p}(\bm{y},\bm{z};\bm{\theta})}}{{\partial {y_j}}}} \Big) + \frac{{\partial { a_{ip}}(\bm{y},\bm{z})}}{{\partial {y_i}}}\Big|\Big|_{Z}\\
%		&+\lambda_{B_2}\Big|\Big|\widehat P_{p}(\bm{y},\bm{z};\bm{\theta})\Big|\Big|_{\partial Z}\Bigg\},
%	\end{aligned}\right.
%	\label{eq:25}
%\end{equation}

\subsubsection{Mesoscopic cell problems and physics-informed constraints}
\label{subsec:meso}

The lower-order mesoscopic cell function $\chi_p(\bm{y})$ is determined by solving the following mesoscopic cell problem.
\begin{equation}
\left\{
\begin{aligned}
&-\frac{\partial}{\partial y_i}
\Big[
\bar a_{ij}(\bm{y})
\big(\delta_{jp}+\frac{\partial\chi_p(\bm{y})}{\partial y_j}\big)
\Big]=0,
&&\bm{y}\in Y,\\
&\frac{1}{|Y|}\int_Y\chi_p(\bm{y})\,d\bm{y}=0,
&&\chi_p\ \text{is }Y\text{-periodic}.
\end{aligned}
\right.
\label{eq:meso_first}
\end{equation}
The macroscopic homogenized material parameters are evaluated by the following formula.
\begin{align}
  a^{\rm hom}_{ij}
  &=
  \avY{
  \bar a_{ip}(\bm{y})
  \Big(\delta_{pj}+\frac{\partial\chi_j(\bm{y})}{\partial y_p}\Big)
  },
  \label{eq:hom_A}\\
  m^{\rm hom}&=\avY{\bar m(\bm{y})}.
  \label{eq:hom_m}
\end{align}
To improve the ability to capture mesoscopic high-frequency oscillation information, high-order mesoscopic cell functions are introduced. The high-order mesoscopic cell functions $\chi_{pq}(\bm{y})$ and $\Gamma(\bm{y})$ are defined by the following auxiliary cell problems.
\begin{equation}
\left\{
\begin{aligned}
&-\frac{\partial}{\partial y_i}
\left(\bar a_{ij}(\bm{y})\frac{\partial \chi_{pq}(\bm{y})}{\partial y_j}\right)
=
a^{\rm hom}_{pq}
-\bar a_{pq}(\bm{y})\\
&\qquad
+\bar a_{pj}(\bm{y})\frac{\partial \chi_q(\bm{y})}{\partial y_j}
+\frac{\partial}{\partial y_i}(\bar a_{ip}(\bm{y})\chi_q(\bm{y})),
&&\bm{y}\in Y,\\
&\frac{1}{|Y|}\int_Y\chi_{pq}(\bm{y})\,d\bm{y}=0,
&&\chi_{pq}\ \text{is }Y\text{-periodic}.
\end{aligned}
\right.
\label{eq:meso_second}
\end{equation}
\begin{equation}
\left\{
\begin{aligned}
&-\frac{\partial}{\partial y_i}
\left(\bar a_{ij}(\bm{y})\frac{\partial \Gamma(\bm{y})}{\partial y_j}\right)
=m^{\rm hom}-\bar m(\bm{y}),
&&\bm{y}\in Y,\\
&\frac{1}{|Y|}\int_Y\Gamma(\bm{y})\,d\bm{y}=0,
&&\Gamma\ \text{is }Y\text{-periodic}.
\end{aligned}
\right.
\label{eq:meso_time}
\end{equation}

%After that, neural network $\widehat \chi_{{p}}(\bm{y};\bm{\theta}_1^*)$ for approximating $\chi_{{p}}(\bm{y})$ is determined by solving the following optimization problem. Moreover, the neural network approximations of other mesoscopic unit cell functions are similar.
%\begin{equation}
%	\left\{\begin{aligned}
%		&\text{Find:}\;\widehat \chi_{{p}}(\bm{y};\bm{\theta}_1^*)\;\text{with}\;\bm{\theta}_1^*\in {\mathbb{R}^\mathcal{D}},\\
%		&\text{s.t.}\;\bm{\theta}_1^*=\mathop{\arg\min}\limits_{\bm{\theta}\in {\mathbb{R}^\mathcal{D}}}\Bigg\{\lambda_{G_1}\Big|\Big| \frac{\partial }{{\partial {y_i}}}\Big( {{\bar a_{ij}}(\bm{y})\frac{{\partial \widehat \chi_{p}(\bm{y};\bm{\theta})}}{{\partial {y_j}}}} \Big) + \frac{{\partial {\bar a_{ip}}(\bm{y})}}{{\partial {y_i}}}\Big|\Big|_{Y}\\
%		&+\lambda_{B_1}\Big|\Big|\widehat \chi_{p}(\bm{y};\bm{\theta})\Big|\Big|_{\partial Y}\Bigg\},
%	\end{aligned}\right.
%	\label{eq:24}
%\end{equation}

\subsubsection{Macroscopic homogenized problem and physics-informed constraint}

The macroscopic temperature $u_0(\bm{x},t)$ can be evaluated by solving the following macroscopic homogenized problem.
\begin{equation}
\left\{ \begin{aligned}
&m^{\rm hom}\frac{\partial u_0(\bm{x},t)}{\partial t}
  -\frac{\partial}{\partial x_i}
  \left(a^{\rm hom}_{ij}\frac{\partial u_0(\bm{x},t)}{\partial x_j}\right)
  =f(\bm{x},t),
  &&(\bm{x},t)\in\Omega\times(0,T],
  \label{eq:hom_pde}\\
&u_0(\bm{x},t)=g(\bm{x},t), &&(\bm{x},t)\in\Gamma_D\times(0,T],\\
&a^{\rm hom}_{ij}\frac{\partial u_0(\bm{x},t)}{\partial x_j}n_i
  =q(\bm{x},t), &&(\bm{x},t)\in\Gamma_N\times(0,T],\\
&u_0(\bm{x},0)=\bar u(\bm{x}), &&\bm{x}\in\Omega.
\end{aligned}\right.
\end{equation}
%After that, neural network $\widehat u_{0}( {{\bm{x},t};\bm{\theta}_0^*})$ for approximating $u_0(\bm{x},t)$ is determined by solving the following optimization problem.
%\begin{equation}
%	\left\{\begin{aligned}
%		&\text{Find:}\;\widehat u_{0}( {{\bm{x},t};\bm{\theta}_0^*})\;\text{with}\;\bm{\theta}_0^*\in {\mathbb{R}^\mathcal{D}},\\
%		&\text{s.t.}\;\bm{\theta}_0^*=\mathop{\arg\min}\limits_{\bm{\theta}\in {\mathbb{R}^\mathcal{D}}}\Bigg\{\lambda_{G_0}\Big|\Big|m^{\rm homo}\frac{\partial \widehat u_{0}( {{\bm{x},t};\bm{\theta}})}{\partial t}- \frac{\partial }{\partial x_i}\big(a_{ij}^{\rm homo}\frac{\partial \widehat u_{0}( {{\bm{x},t};\bm{\theta}})}{\partial x_j}\big)\\
%		& - f(\bm{x},t)\Big|\Big|_{\Omega\times(0,T]}+\lambda_{B_{0,0}}\Big|\Big|\widehat u_{0}( {{\bm{x},t};\bm{\theta}})-g(\bm{x},t)\Big|\Big|_{\Gamma_D\times(0,T]}\\
%&+\lambda_{B_{0,1}}\Big|\Big|a^{\rm hom}_{ij}\frac{\partial \widehat u_{0}( {{\bm{x},t};\bm{\theta}})}{\partial x_j}n_i-q(\bm{x},t)\Big|\Big|_{\Gamma_N\times(0,T]}\\
%&+\lambda_{I_0}\Big|\Big|\widehat u_{0}( {{\bm{x},0};\bm{\theta}})-\bar u(\bm{x})\Big|\Big|_{\Omega}\Bigg\}.
%	\end{aligned}\right.
%	\label{eq:23}
%\end{equation}

Subsequently, the microscopic cell functions $P_p$ and $P_{pq}$, the mesoscopic cell functions $\chi_p$, $\chi_{pq}$, and $\Gamma$, and the macroscopic temperature $u_0$ are approximated by independently constructed randomized neural networks. The resulting approximations are denoted by $\widehat P$, $\widehat\chi$, $\widehat\Gamma$, and $\widehat u_0$. Here, $\widehat P$ and $\widehat\chi$ denote the corresponding families of cell-function approximations.

To wrap up, we can define the high-order three-scale solution $u_{\text{HT-NN}}^{\eps_1\eps_2}(\bm{x},t)$ based on PIRaNN method for time-dependent heat conduction problem (1) of composite materials with hierarchically spatial configurations as below.
\begin{equation}
\begin{aligned}
u_{\text{HT-NN}}^{\eps_1\eps_2}(\bm{x},t)&= \widehat u_0(\bm{x},t)+\eps_1\widehat \chi_p(\bm{y})\frac{\partial \widehat u_0(\bm{x},t)}{\partial x_p}\\
&+\eps_2\Big[\widehat P_k(\bm{y},\bm{z})\frac{\partial \widehat \chi_p(\bm{y})}{\partial y_k}+\widehat P_p(\bm{y},\bm{z})\Big]\frac{\partial \widehat u_0(\bm{x},t)}{\partial x_p}\\
&+\eps_1^2\Big[\widehat \chi_{pq}(\bm{y})\frac{\partial^2 \widehat u_0(\bm{x},t)}{\partial x_p\partial x_q}+\widehat \Gamma(\bm{y})\frac{\partial \widehat u_0(\bm{x},t)}{\partial t}\Big]\\
&+\eps_1\eps_2\Big[
\big(\widehat P_k(\bm{y},\bm{z})\frac{\partial\widehat \chi_{pq}(\bm{y})}{\partial y_k}+\widehat P_p(\bm{y},\bm{z})\widehat \chi_q(\bm{y})\big)\frac{\partial^2\widehat u_0(\bm{x},t)}{\partial x_p\partial x_q}\\
&\qquad+\widehat P_k(\bm{y},\bm{z})\frac{\partial\widehat \Gamma(\bm{y})}{\partial y_k}\frac{\partial \widehat u_0(\bm{x},t)}{\partial t}\Big]\\
&+\eps_2^2\Big[
\widehat P_{pq}(\bm{y},\bm{z})\frac{\partial^2\widehat u_0(\bm{x},t)}{\partial x_p\partial x_q}+\widehat P_{pq}(\bm{y},\bm{z})\frac{\partial\widehat \chi_s(\bm{y})}{\partial y_q}\frac{\partial^2\widehat u_0(\bm{x},t)}{\partial x_p\partial x_s}\\
&\qquad+\widehat P_{pq}(\bm{y},\bm{z})\frac{\partial\widehat \chi_s(\bm{y})}{\partial y_p}\frac{\partial^2\widehat u_0(\bm{x},t)}{\partial x_q\partial x_s}\\
&\qquad+\widehat P_{pq}(\bm{y},\bm{z})\frac{\partial^2\widehat \chi_{rs}(\bm{y})}{\partial y_p\partial y_q}\frac{\partial^2\widehat u_0(\bm{x},t)}{\partial x_r\partial x_s}\\
&\qquad+\widehat P_{pq}(\bm{y},\bm{z})\frac{\partial^2\widehat \Gamma(\bm{y})}{\partial y_p\partial y_q}\frac{\partial \widehat u_0(\bm{x},t)}{\partial t}\Big].
\label{eq:hots_nn_solution}
\end{aligned}
\end{equation}

\section{HOTS-PIRaNN computational framework}
\label{sec:pirnn}
The high-order three-scale model introduced in Section 2 decomposes the original multi-scale PDE constraint of the neural networks into new physical constraints, namely the macroscopic homogenized PDE and the mesoscopic and microscopic cell PDEs. This decomposition enables the method to effectively address the challenges of prohibitive computational cost and the frequency principle and to provide high-accuracy computational performance for three-scale thermal simulation. In this section, we firstly briefly introduce randomized neural network, and then apply the PIRaNN framework to three classes of physical constraints, namely the microscopic and mesoscopic auxiliary cell problems and the macroscopic homogenized problem.
%
%The HOTS-PIRaNN method does not learn the oscillatory temperature field $u^\eps$ directly.
%Instead, it approximates the homogenized temperature $u_0$ and the cell functions
%\begin{equation}
%  P_p,\quad P_{pq},\quad
%  \chi_p,\quad \chi_{pq},
%\end{equation}
%with randomized neural networks and then assembles the high-order three-scale approximation \eqref{eq:linear_hots}.
%The cell problems are solved by the integral-form PIRaNN method proposed in~\cite{shang2023rnnpg}, while the macroscopic homogenized problem is solved by the differential-form space-time PIRaNN approach of~\cite{linghu2025mms}.

\subsection{The fundamental theory of randomized neural network (RaNN)}

A randomized neural network is a shallow network whose hidden-layer parameters are randomly generated and then fixed, so that only the output weights remain unknown.
For a generic input $\bm\zeta\in\R^s$, it is written as
\begin{align}
  \bm\phi(\bm\zeta)
  &=
  \sigma(W_h\bm\zeta+\bm b_h),
  \\
  \mathcal{N}(\bm\zeta;\bm{\theta})
  &=
  W_o\bm\phi(\bm\zeta)
  =
  \sum_{\ell=1}^{M}\theta_\ell\phi_\ell(\bm\zeta),
  \label{eq:rnn}
\end{align}
where $W_h$ and $\bm b_h$ are randomly generated and fixed, while $W_o=(\theta_1,\ldots,\theta_M)$ is the unknown output layer without bias.
Since the hidden parameters are fixed, every derivative of $\mathcal{N}$ is linear in the output weights:
\begin{equation}
  \partial^\alpha_{\bm\zeta} \mathcal{N}(\bm\zeta;\bm{\theta})
  =
  \sum_{\ell=1}^{M}\theta_\ell\partial^\alpha_{\bm\zeta}\phi_\ell(\bm\zeta).
\end{equation}
Here, \(\alpha\in\mathbb N_0^s\) is a multi-index and \(\partial^\alpha_{\bm\zeta}\) denotes the corresponding partial derivative with respect to \(\boldsymbol\zeta\).
All discrete problems below are therefore linear least-squares problems rather than nonlinear training tasks.
For cell functions, the network input is the coordinate $\bm r$ ($\bm r=\bm{y}$ or $\bm{z}$) of unit cells; for the macroscopic problem, it is $(\bm{x},t)$. The corresponding trial functions are constructed in the following subsections.

\subsection{Integral-form PIRaNN for mesoscopic and microscopic cell problems}
\label{subsec:cell_rnnpg}

The cell problems in \eqref{eq:micro_first}--\eqref{eq:micro_second_P} and
\eqref{eq:meso_first}--\eqref{eq:meso_second} may involve discontinuous and high-contrast material parameters.
To avoid differentiating coefficients that jump across material interfaces, we use the integral form of the cell equations.
In the integral form, the material coefficients remain undifferentiated and the spatial derivatives are transferred to the test functions.
For such problems, the corresponding linear system is assembled by the integral-form PIRaNN method~\cite{shang2023rnnpg}.
Let \(D\) denote either the Mi-UC \(Z\) or the Me-UC \(Y\), and let \(\bm r=\bm z\) or \(\bm r=\bm y\) accordingly.

Consider the first-order microscopic cell function $P_p$.
The cell equation \eqref{eq:micro_first} admits the weak form
\begin{equation}
  \int_Z
  a_{ij}
  \left(\delta_{jp}+\frac{\partial P_p}{\partial z_j}\right)
  \frac{\partial v}{\partial z_i}\dd z
  =0,
  \label{eq:cell_weak_P}
\end{equation}
for all admissible test functions $v$, or equivalently
\begin{equation}
  \int_Z
  a_{ij}
  \frac{\partial P_p}{\partial z_j}
  \frac{\partial v}{\partial z_i}\dd z
  =
  -\int_Z a_{ip}\frac{\partial v}{\partial z_i}\dd z .
  \label{eq:cell_weak}
\end{equation}
In \eqref{eq:cell_weak}, the coefficient $a_{ij}$ is never differentiated, so the discontinuity of the material parameters at phase interfaces does not produce singular coefficient derivatives.

Let \(w\) be the cell function, \(K_{ij}(\bm r)\) the thermal conductivity components, and \(s(\bm r)\) the source term, with \(\bm r\in D\). For a generic cell equation
\begin{equation}
  -\frac{\partial}{\partial r_i}
  \left(K_{ij}(\bm r)\frac{\partial w}{\partial r_j}\right)
  =
  s(\bm r),
  \qquad \bm r\in D,
  \label{eq:generic_cell_pde}
\end{equation}
with Dirichlet data $w=g_D$ on $\Gamma_D$ and Neumann data
$K_{ij}\partial w/\partial r_j n_i=g_N$ on $\Gamma_N$, the weak form is: find $w$ such that for every test function $v$ vanishing on $\Gamma_D$,
\begin{equation}
  \int_D
  K_{ij}\frac{\partial w}{\partial r_j}
  \frac{\partial v}{\partial r_i}\dd\bm r
  =
  \int_D s v\dd\bm r
  +
  \int_{\Gamma_N} g_N v\dd s .
  \label{eq:generic_cell_weak}
\end{equation}
The Neumann condition enters \eqref{eq:generic_cell_weak} through the boundary integral, while the Dirichlet condition is imposed as pointwise equations at boundary sampling points.

\begin{remark}[Periodic boundary conditions]
The cell problems stated in Section 2 are periodic zero-mean problems.
  Under the conditions that the Mi-UC possesses geometric symmetry and the material parameter tensor is of diagonal form, we adopt the homogeneous Dirichlet condition instead of the classical periodic boundary condition to solve the cell functions. This substitution has been verified as an effective numerical treatment in multi-scale asymptotic analysis~\cite{cao2006multiscale,dong2018multiscale}: under the corresponding symmetry assumptions, it guarantees the consistency of the macroscopic homogenized coefficients and avoids the extra complexity of imposing periodicity constraints in the neural network implementation.
  The Mi-UCs and Me-UCs involved in the experiments of Section 6 satisfy this symmetry assumption, so no periodic matching or zero-mean constraints are added to \eqref{eq:cell_ls}.
\end{remark}

  In the PIRaNN discretization, the trial function is $w_\sigma(\bm r)=\sum_{\ell=1}^{M}\theta_\ell\phi_\ell(\bm r)$, and the test functions $\{v_k\}_{k=1}^{N_t}$ are bilinear or trilinear finite-element basis functions on a uniform partition of the Me-UC and Mi-UC, depending on the spatial dimension.
The integrals are evaluated elementwise with Gauss-Legendre quadrature.
Substituting $w_\sigma$ into \eqref{eq:generic_cell_weak} gives the linear system
\begin{equation}
  A\bm{\theta}=F,
  \label{eq:cell_system}
\end{equation}
with
\begin{align}
  A_{k\ell}
  &=
  \int_D
  K_{ij}\frac{\partial \phi_\ell}{\partial r_j}
  \frac{\partial v_k}{\partial r_i}\dd\bm r,
  \\
  F_k
  &=
  \int_D s v_k\dd\bm r
  +
  \int_{\Gamma_N} g_N v_k\dd s .
\end{align}
At boundary sampling points $\{\bm r_b\}_{b=1}^{N_b}\subset\Gamma_D$, we append the equations
\begin{equation}
  \sum_{\ell=1}^{M}\theta_\ell\phi_\ell(\bm r_b)=g_D(\bm r_b),
  \label{eq:cell_dirichlet}
\end{equation}
and solve the least-squares problem
\begin{equation}
  \bm{\theta}^\ast
  =
  \arg\min_{\bm{\theta}}
  \left\|
  \begin{bmatrix}
    A\\
    B
  \end{bmatrix}
  \bm{\theta}
  -
  \begin{bmatrix}
    F\\
    G
  \end{bmatrix}
  \right\|_2^2,
  \label{eq:cell_ls}
\end{equation}
where $B$ and $G$ collect the boundary equations \eqref{eq:cell_dirichlet}.

The output weights $\bm{\theta}^\ast$ are obtained separately for each required cell function. The resulting approximations are denoted by $\widehat P_p$, $\widehat P_{pq}$, $\widehat\chi_p$, $\widehat\chi_{pq}$, and $\widehat\Gamma$.

\begin{figure}[t]
  \centering
  \includegraphics[width=\linewidth,keepaspectratio]{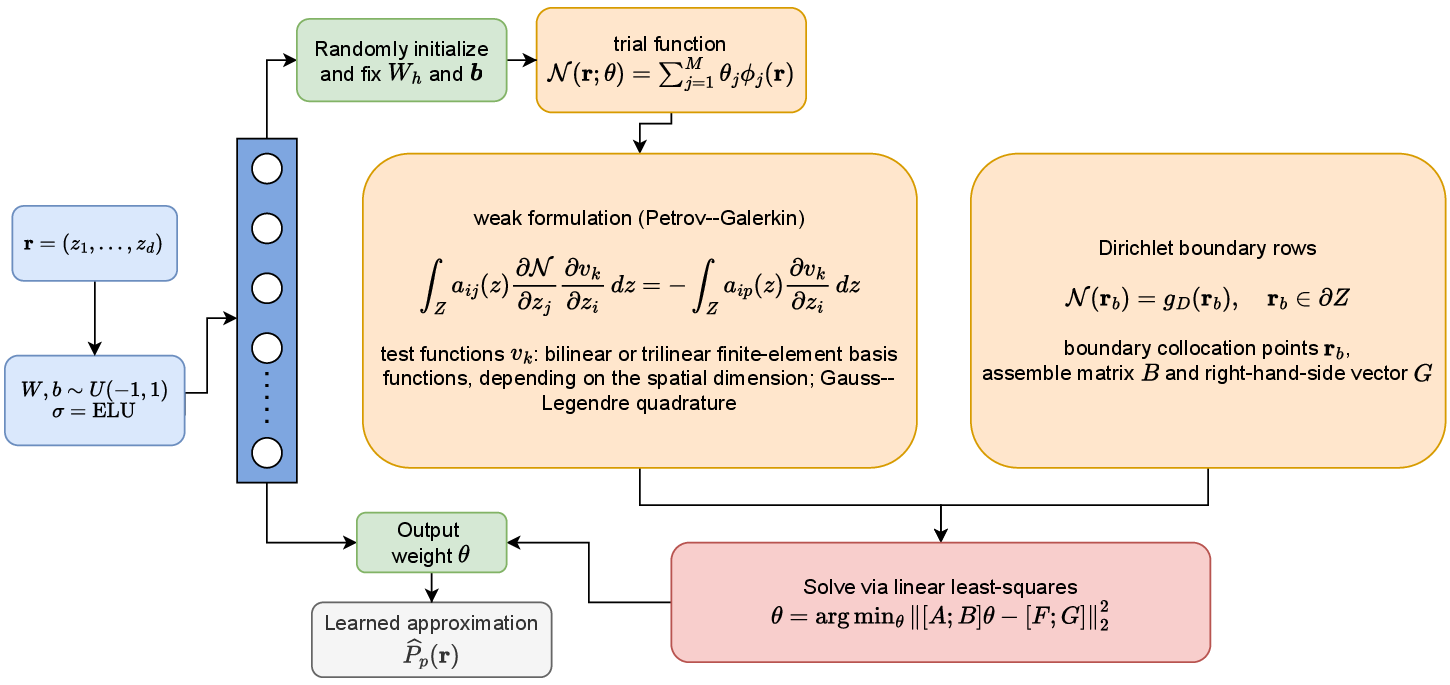}
  \caption{The schematic for solving the first-order microscopic cell function $P_p$ by the integral-form PIRaNN}
  \label{fig:pirnn_cell}
\end{figure}

The complete workflow of the integral-form PIRaNN for a generic cell function is summarized in Figure~\ref{fig:pirnn_cell}.

The same construction applies to the mesoscopic cell function $\chi_p$ with $K_{ij}=\bar a_{ij}(\bm y)$, $D=Y$, and to the high-order cell functions $P_{pq}$, $\chi_{pq}$, and $\Gamma$ with the corresponding coefficients and source terms.

\subsection{Space-time PIRaNN for the macroscopic homogenized problem}
\label{subsec:macro_pirnn}

The macroscopic homogenized heat equation \eqref{eq:hom_pde} is solved in the full space-time cylinder $\Omega\times(0,T]$.
The randomized trial function is
\begin{equation}
  U_\sigma(\bm{x},t)
  =
  \mathcal{B}(\bm{x},t)
  +\mathcal{D}(\bm{x},t)
  \sum_{\ell=1}^{M_{\rm mac}}\theta_\ell\phi_\ell(\bm{x},t),
  \label{eq:mac_trial}
\end{equation}
where $\mathcal{B}$ embeds the prescribed Dirichlet and initial data, and $\mathcal{D}$ vanishes on the hard-constrained part of the parabolic boundary.
For example, if $u_0=g$ on $\Gamma_D$ and $u_0(\bm{x},0)=\bar u(\bm{x})$ are strongly imposed, $\mathcal{D}$ may be chosen as a product of a time factor and an approximate distance to $\Gamma_D$.

Let $\mathcal{S}_r$, $\mathcal{S}_D$, $\mathcal{S}_N$, and $\mathcal{S}_0$ be collocation points in the interior, Dirichlet boundary, Neumann boundary, and initial time slice, respectively.
At an interior point $(\bm{x}_a,t_a)\in\mathcal{S}_r$, define
\begin{equation}
  \mathcal{R}_{\rm mac}(\bm{x}_a,t_a;\bm{\theta})
  =
  m^{\rm hom}\frac{\partial U_\sigma}{\partial t}
  -
  \frac{\partial}{\partial x_i}
  \left(
  a^{\rm hom}_{ij}
  \frac{\partial U_\sigma}{\partial x_j}
  \right)
  -f(\bm{x}_a,t_a).
  \label{eq:macro_residual}
\end{equation}
Since $U_\sigma$ is linear in $\bm{\theta}$, the residual \eqref{eq:macro_residual} can be written as $\mathcal{R}_{\rm mac}(\bm{x}_a,t_a;\bm{\theta})=(\mathsf{A}_r\bm{\theta}-\mathsf{F}_r)_a$, so evaluating it at the collocation points is equivalent to assembling the rows of the least-squares system.
The collocated macroscopic problem has the block form
\begin{equation}
  \begin{bmatrix}
    \mathsf{A}_{r}\\
    \mu_D\mathsf{A}_{D}\\
    \mu_N\mathsf{A}_{N}\\
    \mu_0\mathsf{A}_{0}
  \end{bmatrix}
  \bm{\theta}
  =
  \begin{bmatrix}
    \mathsf{F}_{r}\\
    \mu_D\mathsf{G}_{D}\\
    \mu_N\mathsf{G}_{N}\\
    \mu_0\mathsf{G}_{0}
  \end{bmatrix},
  \label{eq:macro_linear_system}
\end{equation}
where the four block rows correspond to the PDE, Dirichlet data, Neumann data, and initial data.
If $\mathcal{B}$ and $\mathcal{D}$ impose Dirichlet and initial data exactly, the rows $\mathsf{A}_{D}$ and $\mathsf{A}_{0}$ are omitted.
The output weights are obtained from
\begin{equation}
  \bm{\theta}^\ast
  =
  \arg\min_{\bm{\theta}}
  \left\|
  \mathsf{A}_{\rm mac}\bm{\theta}-\mathsf{F}_{\rm mac}
  \right\|_2^2,
  \label{eq:mac_loss}
\end{equation}
where
\[
\mathsf A_{\rm mac}
=
\begin{bmatrix}
\mathsf A_r\\
\mu_D\mathsf A_D\\
\mu_N\mathsf A_N\\
\mu_0\mathsf A_0
\end{bmatrix},
\qquad
\mathsf F_{\rm mac}
=
\begin{bmatrix}
\mathsf F_r\\
\mu_D\mathsf G_D\\
\mu_N\mathsf G_N\\
\mu_0\mathsf G_0
\end{bmatrix}.
\]
No fixed-point iteration is needed in the present linear heat conduction model because $m^{\rm hom}$ and $a^{\rm hom}_{ij}$ do not depend on $U_\sigma$.

The learned macroscopic temperature is denoted by
\begin{equation}
  \widehat u_0(\bm{x},t)=U_\sigma(\bm{x},t;\bm{\theta}^\ast).
  \label{eq:mac_approx}
\end{equation}

\subsection{Derivative evaluation and assembly interface}

The entries of the cell and macroscopic matrices can be computed by automatic differentiation of the random features.
For large-scale problems, finite differences can also be used to reduce automatic-differentiation overhead.
For a space-time random feature approximation $U_\sigma$, the central differences
\begin{align}
	\frac{\partial U_\sigma}{\partial x_i}(\bm{x},t)
	&\approx\frac{1}{2h}\Big[
	U_\sigma(\bm{x}+h\bm{e}_i,t)
	-U_\sigma(\bm{x}-h\bm{e}_i,t)\Big],\\
	\frac{\partial^2 U_\sigma}{\partial x_i^2}(\bm{x},t)
	&\approx\frac{1}{h^2}\Big[
	U_\sigma(\bm{x}+h\bm{e}_i,t)
	-2U_\sigma(\bm{x},t)
	+U_\sigma(\bm{x}-h\bm{e}_i,t)\Big],\\
	\frac{\partial^2 U_\sigma}{\partial x_i\partial x_j}(\bm{x},t)
	&\approx\frac{1}{4h^2}\Big[
	U_\sigma(\bm{x}+h\bm{e}_i+h\bm{e}_j,t)\\
	&\qquad -U_\sigma(\bm{x}+h\bm{e}_i-h\bm{e}_j,t)\\
	&\qquad -U_\sigma(\bm{x}-h\bm{e}_i+h\bm{e}_j,t)\\
	&\qquad +U_\sigma(\bm{x}-h\bm{e}_i-h\bm{e}_j,t)\Big],\quad i\neq j.
\end{align}
give matrix entries that remain linear in the output weights.
After solving \eqref{eq:cell_ls} and \eqref{eq:mac_loss}, the learned functions are substituted into \eqref{eq:hots_nn_solution}.
Automatic differentiation is then used to evaluate $\partial_t\widehat u_0$, $\grad_x\widehat u_0$, and $\grad_x^2\widehat u_0$ required by the high-order three-scale approximation.

\section{Two-Stage Offline-Online Algorithm}
\label{sec:algorithm}

The two-stage algorithm follows the spirit of the efficient algorithm in~\cite{dong2025hotsa}, but it is simplified for the linear model.
The offline stage computes the cell-function approximations by the integral-form PIRaNN and evaluates the homogenized coefficients by quadrature. The online stage solves the macroscopic homogenized problem with the differential-form space-time PIRaNN and assembles the three-scale temperature field algebraically.

\begin{figure}[t]
  \centering
  \includegraphics[width=\linewidth,keepaspectratio]{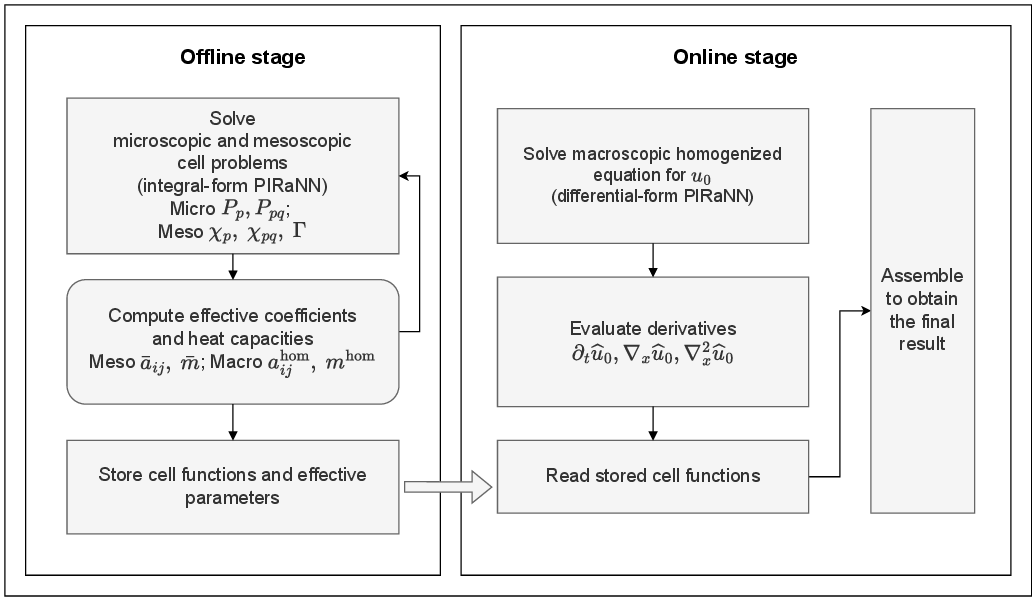}
  \caption{The flowchart of the two-stage offline-online algorithm}
  \label{fig:twostage_flowchart}
\end{figure}

The overall procedure of the two-stage algorithm is illustrated in Figure~\ref{fig:twostage_flowchart}.

\subsection{Offline stage}

\begin{enumerate}
  \item Generate Gauss--Legendre quadrature points and weights on the Mi-UC \(Z\) and the Me-UC \(Y\), and define the corresponding test functions for evaluating the integrals in the cell integral forms.
  \item For each direction $p=1,\ldots,d$, solve the microscopic PIRaNN problem \eqref{eq:cell_weak} for $P_p$.
  \item Compute the mesoscopic effective conductivity components $\bar a_{ij}(\bm y)$, $i,j=1,\ldots,d$, from \eqref{eq:meso_effective_A} and the mesoscopic average heat capacity $\bar m$ from \eqref{eq:meso_effective_m}.
  \item Solve the high-order microscopic PIRaNN problem \eqref{eq:micro_second_P} for $P_{pq}$.
  \item For each direction $p=1,\ldots,d$, solve the mesoscopic PIRaNN problem \eqref{eq:generic_cell_weak} for $\chi_p$.
  \item Compute the macroscopic homogenized conductivity components $a^{\rm hom}_{ij}$, $i,j=1,\ldots,d$, from \eqref{eq:hom_A} and the macroscopic effective heat capacity $m^{\rm hom}$ from \eqref{eq:hom_m}.
  \item Solve the mesoscopic high-order PIRaNN problems \eqref{eq:meso_second} and \eqref{eq:meso_time} for the high-order mesoscopic cell functions $\chi_{pq}$ and $\Gamma$, respectively.
\end{enumerate}

\subsection{Online stage}

\begin{enumerate}
  \item Solve the macroscopic homogenized problem \eqref{eq:hom_pde} by the differential-form PIRaNN least-squares system \eqref{eq:mac_loss}.
\item Use automatic differentiation or finite differences to evaluate $\partial_t\widehat u_0$, $\grad_x\widehat u_0$, and $\grad_x^2\widehat u_0$.
  \item Evaluate the learned cell functions at $\bm y=\bm x/\eps_1$ and $\bm z=\bm x/\eps_2$.
  \item Assemble the HOTS-PIRaNN temperature $u_{\mathrm{HT-NN}}^{\eps_1\eps_2}$ by \eqref{eq:hots_nn_solution}.
\end{enumerate}

\begin{remark}
The nonlinear two-stage algorithm requires fixed-point iterations in the online macroscopic solve because the effective parameters depend on temperature.
In the linear model, this step is removed.
This is a major computational simplification and makes the online stage especially suitable for repeated simulations with different sources, boundary data, or initial states.
\end{remark}

\section{Error Estimate of the HOTS-PIRaNN method}
\label{sec:error}

Let \(u^{\eps_1\eps_2}\) be the exact solution of three-scale problem
\eqref{eq:linear_original}, and let \(u_{\text{HT}}^{\eps_1\eps_2}\)
be the HOTS approximate solution in \eqref{eq:linear_hots}. The HOTS-PIRaNN approximate solution \(u_{\text{HT-NN}}^{\eps_1\eps_2}\) is obtained by replacing the exact functions
\(u_0,P_p,P_{pq},\chi_p,\chi_{pq},\Gamma\) in the HOTS assembly by their
PIRaNN approximations
\(\widehat u_0,\widehat P_p,\widehat P_{pq},
\widehat\chi_p,\widehat\chi_{pq},\widehat\Gamma\).
Set
\begin{equation}
\mathcal C
=
\{P_p,P_{pq},\chi_p,\chi_{pq},\Gamma\}.
\label{eq:cell_function_set}
\end{equation}

Let \(D_s\) denote the smooth material subdomains in a unit cell. For a
piecewise smooth function \(w\), define
\begin{equation}
\|w\|_{L^\infty_{\rm pw}}
=
\max_s\|w\|_{L^\infty(D_s)},
\qquad
\|w\|_{L^2_{\rm pw}}^2
=
\sum_s\|w\|_{L^2(D_s)}^2.
\label{eq:piecewise_norms}
\end{equation}
The same convention is used for gradients. Since the interfaces have
measure zero, the piecewise norms are well defined.

The error is measured by
\begin{equation}
\|w\|_E^2
=
\sup_{0\le t\le T}\|w(\cdot,t)\|_{L^2(\Omega)}^2
+
\int_0^T\|\nabla_xw(\cdot,t)\|_{L^2(\Omega)}^2\dd t.
\label{eq:energy_norm}
\end{equation}

\begin{assumption}[Regularity and scale separation]
\label{assump:error_regularity}
The homogenized solution satisfies
\begin{equation}
u_0\in L^\infty(0,T;H^4(\Omega)),
\end{equation}
\begin{equation}
\begin{aligned}
\partial_tu_0&\in L^\infty(0,T;H^2(\Omega)),
\partial_t^2u_0&\in L^\infty(0,T;H^1(\Omega)).
\end{aligned}
\end{equation}
The material interfaces are smooth, and
\begin{equation}
0<\eps_2\ll\eps_1\ll1.
\end{equation}
For the convergence statement below, we further assume
\(\eps_2=o(\eps_1^2)\).
The cell problems are understood with periodic zero-mean conditions. If
homogeneous Dirichlet cell problems are used, the unit cells satisfy the
usual symmetry conditions. The macroscopic boundary conditions are compatible
with the HOTSA estimate.
\end{assumption}

Define
\begin{equation}
\delta_{\rm cell}
=
\max_{\mathcal W\in\mathcal C}
\left[
\|\mathcal W-\widehat{\mathcal W}\|_{L^\infty_{\rm pw}}
+
\|\nabla(\mathcal W-\widehat{\mathcal W})\|_{L^2_{\rm pw}}
\right],
\label{eq:cell_error}
\end{equation}
\begin{equation}
\delta_U
=
\|u_0-\widehat u_0\|_{L^\infty(0,T;H^3(\Omega))}
+
\|\partial_t(u_0-\widehat u_0)\|_{L^\infty(0,T;H^2(\Omega))},
\label{eq:macro_error}
\end{equation}
and
\begin{equation}
\delta_{\rm NN}=\delta_U+\delta_{\rm cell}.
\label{eq:nn_error}
\end{equation}

\begin{lemma}[Random-feature function approximation]
\label{lem:random_feature_approximation}
According to Corollary 6 in \cite{gonon2023} and the randomized-network
approximation results in \cite{deRyck2025}, for every smooth material
subdomain \(D_s\), every \(u\in C^1(\overline{D_s})\), and every \(\tau>0\),
there exists a randomized neural network \(u_\sigma\) such that
\begin{equation}
\sup_{\bm x\in\overline{D_s}}|u_\sigma(\bm x)-u(\bm x)|
+
\|\nabla(u_\sigma-u)\|_{L^2(D_s)}
<
\tau.
\end{equation}
\end{lemma}

\begin{assumption}[High-order derivatives approximation]
\label{assump:error_high_order}
Whereas Lemma~\ref{lem:random_feature_approximation} controls the
low-order function approximation, we assume that the networks can be chosen for every
\(\tau>0\) such that
\begin{equation}
\delta_U<\tau,
\qquad
\delta_{\rm cell}<\tau.
\end{equation}
Consequently, \(\delta_{\rm NN}<2\tau\).

There exists a constant \(\Lambda\), independent of \(\eps_1\) and \(\eps_2\),
such that all exact and approximate cell functions in \(\mathcal C\), their
derivatives up to the required piecewise orders, and the derivatives of
\(u_0,\widehat u_0\) appearing in the HOTS assembly are bounded by
\(\Lambda\). The approximation errors of second and higher derivatives of
the cell functions are not required to be small.
\end{assumption}

\begin{lemma}[HOTS model error]
\label{lem:hots_model_error}
According to the HOTSA error estimate in \cite{dong2025hotsa}, under
Assumption~\ref{assump:error_regularity} and the hypotheses of that estimate,
the exact solution and the HOTS approximation satisfy
\begin{equation}
\|u^{\eps_1\eps_2}-u_{\text{HT}}^{\eps_1\eps_2}\|_E
\le
C_T
\left(
\eps_1
+
\eps_1^{-2}\eps_2
+
\eps_1^{-1}\eps_2
\right).
\label{eq:model_error}
\end{equation}
Here \(\Gamma\) corresponds to the auxiliary function \(A^0\) in the
complete HOTSA expansion. After linearization, the nonlinear products
vanish, and the remaining \(D\)-type truncation terms associated with
\(\chi_p,\chi_{pq}\) and \(\Gamma\) are absorbed into
\eqref{eq:model_error}.
\end{lemma}

\begin{theorem}[HOTS-PIRaNN error estimate]
\label{thm:error}
Under Lemma~\ref{lem:random_feature_approximation},
Assumption~\ref{assump:error_high_order}, and
Lemma~\ref{lem:hots_model_error}, there exists
\(C_T(\Lambda)>0\), independent of \(\eps_1,\eps_2\), such that
\begin{equation}
\|u^{\eps_1\eps_2}-u_{\text{HT-NN}}^{\eps_1\eps_2}\|_E
\le
C_T(\Lambda)
\left[
\eps_1
+
\eps_1^{-2}\eps_2
+
\eps_1^{-1}\eps_2
+
\delta_{\rm NN}
\right].
\label{eq:main_error}
\end{equation}
\end{theorem}

\begin{proof}
By the triangle inequality,
\begin{equation}
\|u^{\eps_1\eps_2}-u_{\text{HT-NN}}^{\eps_1\eps_2}\|_E
\le
\|u^{\eps_1\eps_2}-u_{\text{HT}}^{\eps_1\eps_2}\|_E
+
\|u_{\text{HT}}^{\eps_1\eps_2}
-
u_{\text{HT-NN}}^{\eps_1\eps_2}\|_E.
\label{eq:error_triangle}
\end{equation}
The first term is estimated by Lemma~\ref{lem:hots_model_error}.

For the second term, each monomial in the HOTS assembly contains at most three factors.
To simplify the notation, let \(X_1,\ldots,X_m\), \(m=2,3\), denote arbitrary factors in such a monomial, and let \(\widehat X_i\) denote the corresponding factor after replacing the exact functions by their network approximations.
We use the following algebraic identities:
\begin{equation}
X_1X_2-\widehat X_1\widehat X_2
=
(X_1-\widehat X_1)X_2
+
\widehat X_1(X_2-\widehat X_2)
\label{eq:two_factor_identity}
\end{equation}
and
\begin{equation}
X_1X_2X_3-\widehat X_1\widehat X_2\widehat X_3
=
(X_1-\widehat X_1)X_2X_3
+
\widehat X_1(X_2-\widehat X_2)X_3
+
\widehat X_1\widehat X_2(X_3-\widehat X_3).
\label{eq:three_factor_identity}
\end{equation}
Applying these identities to the assembled terms, every term in
\(u_{\text{HT}}-u_{\text{HT-NN}}\) contains one network-error factor,
while the remaining factors are controlled by \(\Lambda\).

By the product rule and H\"older's inequality, for
\[
X_i,X_j\in L^\infty(\Omega_T)\cap L^2(0,T;H^1(\Omega)),
\]
\noindent we have
\begin{equation}
\|X_iX_j\|_E
\le
C_T
\left(
\|X_i\|_{L^\infty}+\|\nabla X_i\|_{L^2}
\right)
\left(
\|X_j\|_{L^\infty}+\|\nabla X_j\|_{L^2}
\right).
\label{eq:product_estimate}
\end{equation}

For the time-corrector terms,
\begin{align}
&\eps_1^2\Gamma\partial_tu_0
-\eps_1^2\widehat\Gamma\partial_t\widehat u_0
\nonumber\\
&\quad=\eps_1^2
\Big[(\Gamma-\widehat\Gamma)\partial_tu_0
+\widehat\Gamma\partial_t(u_0-\widehat u_0)\Big],\\
&\eps_1\eps_2P_k\partial_k\Gamma\partial_tu_0
-\eps_1\eps_2\widehat P_k\partial_k\widehat\Gamma\partial_t\widehat u_0
\nonumber\\
&\quad=\eps_1\eps_2
\Big[(P_k-\widehat P_k)\partial_k\Gamma\partial_tu_0
\nonumber\\
&\qquad+\widehat P_k\partial_k(\Gamma-\widehat\Gamma)\partial_tu_0
\nonumber\\
&\qquad+\widehat P_k\partial_k\widehat\Gamma
\partial_t(u_0-\widehat u_0)\Big],
\end{align}
and
\begin{equation}
\begin{aligned}
&\eps_2^2
\left(
P_{pq}\partial_p\partial_q\Gamma\partial_tu_0
-
\widehat P_{pq}\partial_p\partial_q\widehat\Gamma
\partial_t\widehat u_0
\right)\\
&\quad=
\eps_2^2
\Big[
(P_{pq}-\widehat P_{pq})
\partial_p\partial_q\Gamma\partial_tu_0+\widehat P_{pq}
\partial_p\partial_q(\Gamma-\widehat\Gamma)\partial_tu_0\\
&\qquad+\widehat P_{pq}
\partial_p\partial_q\widehat\Gamma
\partial_t(u_0-\widehat u_0)
\Big].
\end{aligned}
\end{equation}
The terms containing \(\Gamma-\widehat\Gamma\) and
\(\partial_t(u_0-\widehat u_0)\) are controlled by
\(\delta_{\rm NN}\). The term containing
\(\partial_p\partial_q(\Gamma-\widehat\Gamma)\) is bounded by
\(\Lambda\), and its scale factor is at most
\(\eps_1^{-1}\eps_2\). Hence these terms contribute at most
\(C(\Lambda)(\delta_{\rm NN}+\eps_1^{-1}\eps_2)\).

The remaining terms have the same product structure; their estimates follow
from \eqref{eq:product_estimate} and the uniform bound \(\Lambda\).
Therefore
\begin{equation}
\|u_{\text{HT}}^{\eps_1\eps_2}
-
u_{\text{HT-NN}}^{\eps_1\eps_2}\|_E
\le
C_T(\Lambda)
\left(
\delta_{\rm NN}
+
\eps_1^{-1}\eps_2
\right).
\label{eq:assembly_error}
\end{equation}

Finally, substituting \eqref{eq:model_error} and
\eqref{eq:assembly_error} into the triangle inequality, and noting that
\(\eps_1^{-1}\eps_2\) is already contained in \eqref{eq:model_error}, we
obtain \eqref{eq:main_error}. This establishes the asserted error estimate
under the stated assumptions.
\end{proof}

\section{Numerical Experiments}
\label{sec:numerical}

This section presents four numerical examples to examine the numerical performance of the proposed HOTS-PIRaNN method for three-scale heat conduction problems in composite materials with strongly discontinuous and high-contrast material parameters.

The computational domain is the $d$-dimensional unit cube $\Omega=(0,1)^d$, where $d=2$ or $d=3$ denotes the spatial dimension.
The final time is $T=5$.
The initial temperature is zero and homogeneous Dirichlet boundary conditions are imposed on the whole boundary.
The volumetric heat source is the constant $f\equiv 10$.

To quantify the numerical accuracy, let $u_{\rm ref}$ and $u_{\rm num}$ denote the reference and numerical solutions, respectively.
For a scalar function $v$, the $H^1$ semi-norm is defined by
$|v|_{H^1(\Omega)}=\norm{\nabla v}_{L^2(\Omega)^d}$.
The time-dependent relative errors are defined by
\begin{align}
  e_{L^2}(t)
  &=
  \frac{\norm{u_{\rm ref}(\cdot,t)-u_{\rm num}(\cdot,t)}_{L^2(\Omega)}}
       {\norm{u_{\rm ref}(\cdot,t)}_{L^2(\Omega)}},
  \\
  e_{H^1}(t)
  &=
  \frac{|u_{\rm ref}(\cdot,t)-u_{\rm num}(\cdot,t)|_{H^1(\Omega)}}
       {|u_{\rm ref}(\cdot,t)|_{H^1(\Omega)}}.
\end{align}
Since the numerical solution is less accurate in the initial transient, the reported errors are computed as time averages over the stabilized interval $I=[t_s,T]$, where $t_s$ denotes the starting time of the averaging interval:
\begin{align}
  E_{L^2}
  &=
  \frac{1}{T-t_s}\int_{t_s}^{T} e_{L^2}(t)\,\dd t,\\
  E_{H^1}
  &=
  \frac{1}{T-t_s}\int_{t_s}^{T} e_{H^1}(t)\,\dd t.
\end{align}
The numerical results show that the errors stabilize well before $t=1$. Therefore, the reported averages are computed over the full stabilized interval $I=[1,5]$ by setting $t_s=1$.
Because the $H^1$ semi-norm error measures the spatial gradient and is more sensitive to the microscopic oscillations of the multi-scale temperature field, it is used as the main accuracy indicator, whereas the $L^2$ error serves as a secondary indicator.

All experiments were run on a machine equipped with an Intel Core i7-10750H CPU and an NVIDIA GeForce GTX 1660 Ti GPU.
The proposed PIRaNN solver was implemented in Python 3.8, and the fine-scale FEM and HOTS-FEM computations were performed with FreeFEM software.

\subsection{Example I: three-scale thermal simulation of 2D composite structure I}

\begin{figure}[t]
  \centering
  \includegraphics[width=\linewidth]{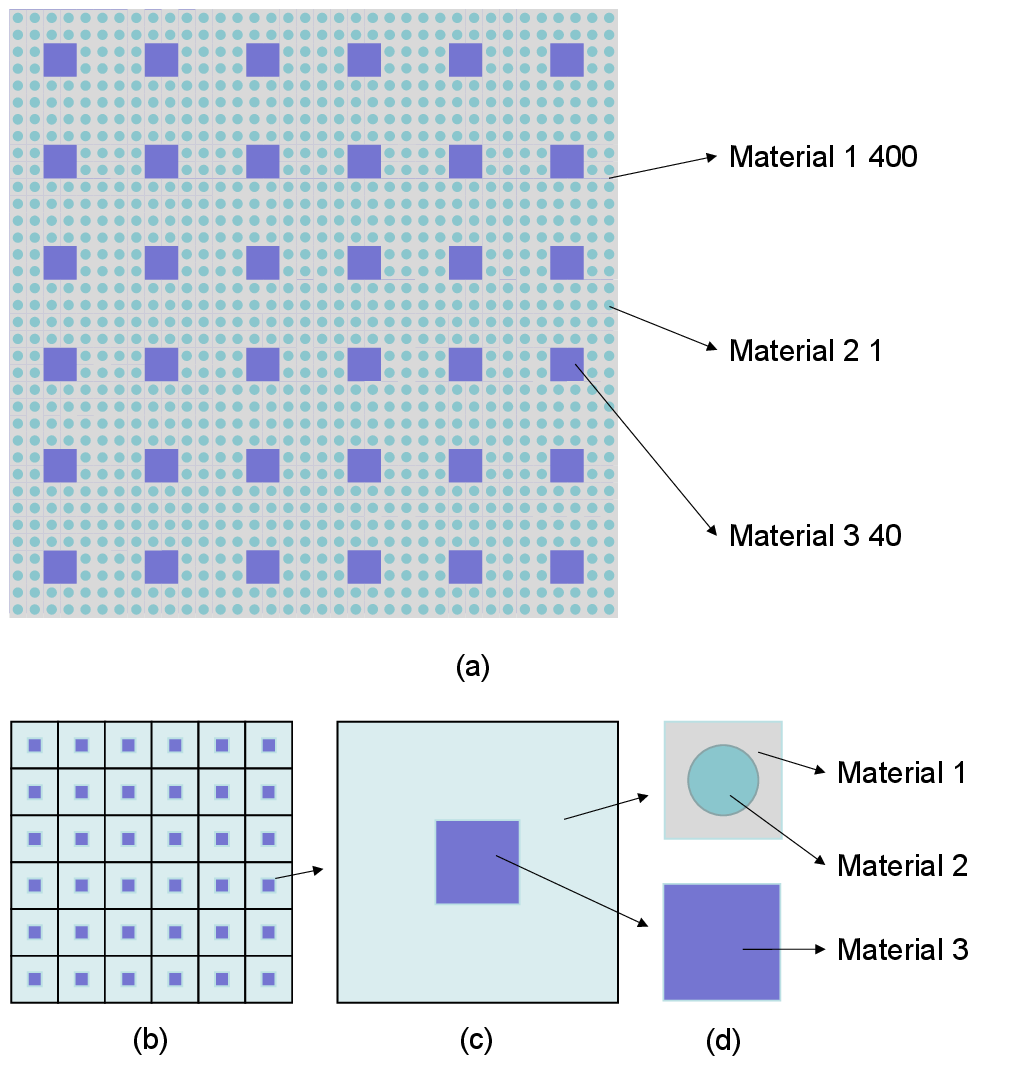}
  \caption{The $6\times6$ hierarchical structure: (a) multi-scale structure; (b) macroscopic domain with $6\times6$ mesoscopic cells; (c) mesoscopic cell $Y$ with a central square inclusion; (d) microscopic cell $Z$ in the mesoscopic matrix and the homogeneous mesoscopic inclusion, with Material 1 ($a_1=400$), Material 2 ($a_2=1$), and Material 3 ($a_3=40$)}
  \label{fig:exp1_structure}
\end{figure}

This example considers a two-dimensional three-scale composite structure, and its main purpose is to examine the ability of HOTS-PIRaNN to approximate the macroscopic temperature field and the microscopic oscillations.
The material is described by two nested periodic unit-cell configurations, namely the mesoscopic unit cell (Me-UC) and the microscopic unit cell (Mi-UC).
The computational domain consists of a $6\times6$ periodic arrangement of Me-UCs, with $\eps_1=1/6$ and $\eps_2=1/36$.
The Me-UC consists of a central mesoscopic inclusion and the surrounding matrix, while the Mi-UC consists of a central microscopic inclusion and the microscopic matrix.
In this example, the Mi-UC is periodically arranged in the mesoscopic matrix, and the mesoscopic inclusion is homogeneous.
The material parameters are $a_1=400$ for Material 1, $a_2=1$ for Material 2, and $a_3=40$ for Material 3.
Figure~\ref{fig:exp1_structure} shows the three-scale structure, including the macroscopic $6\times6$ region, the Me-UC, and the Mi-UC in the mesoscopic matrix.

The conductivity is isotropic and constant in each material phase.
Let $a_k$, $k=1,2,3$, denote the scalar conductivity of Material $k$; then
\[
a_{ij}=a_k\delta_{ij}
\]
in phase $k$.
To highlight the influence of the conductivity contrast on the multi-scale temperature field, the numerical examples consider the case in which the volumetric heat capacity is the same positive constant throughout the computational domain and in all material phases.
Since a globally constant volumetric heat capacity only changes the time scale of the parabolic equation, we choose a suitable time scale and adopt the dimensionless time variable such that
\begin{equation*}
  \rho^{\eps_1\eps_2}c^{\eps_1\eps_2}\equiv1.
\end{equation*}
Then
\begin{equation*}
\begin{aligned}
  \bar m(\bm{y})=\avZ{\rho c}=1,
  \qquad\\
  m^{\rm hom}=\avY{\bar m(\bm{y})}=1.
\end{aligned}
\end{equation*}
In this dimensionless time variable, \eqref{eq:meso_time} reduces to
\begin{equation*}
  -\frac{\partial}{\partial y_i}
  \left(
  \bar a_{ij}
  \frac{\partial\Gamma}{\partial y_j}
  \right)=0.
\end{equation*}
Because $\bar a_{ij}$ is uniformly elliptic, the periodic and zero-mean conditions on $\Gamma$ imply
$\Gamma\equiv0$.
Consequently, the mesoscopic cell function $\Gamma$ does not need to be solved in the numerical examples.
The offline stage only needs to solve the cell problems for $P_p$, $P_{pq}$, $\chi_p$, and $\chi_{pq}$, and to compute the mesoscopic effective conductivity components $\bar a_{ij}$ and the macroscopic homogenized conductivity components $a^{\rm hom}_{ij}$.
This simplification concentrates the error sources in the cell and macroscopic homogenization problems.

This example compares the solutions obtained by the following methods: Reference (fine-scale FEM), the first-order two-scale homogenized method, the lower-order three-scale method, HOTS-FEM, and HOTS-PIRaNN.
Reference (fine-scale FEM) denotes the reference solution computed on a fine-scale FEM mesh that resolves both the mesoscopic and microscopic scales.
HOTS-FEM and HOTS-PIRaNN both employ the same reduced high-order three-scale formulation for a constant volumetric heat capacity.
They differ only in the discretization and solution of the cell and macroscopic problems: HOTS-FEM uses a standard finite element method, whereas HOTS-PIRaNN uses randomized neural networks.
Therefore, the accuracy difference between the two HOTS methods mainly reflects the influence of the numerical solver.

\begin{figure}[t]
  \centering
  \includegraphics[width=\linewidth,keepaspectratio]{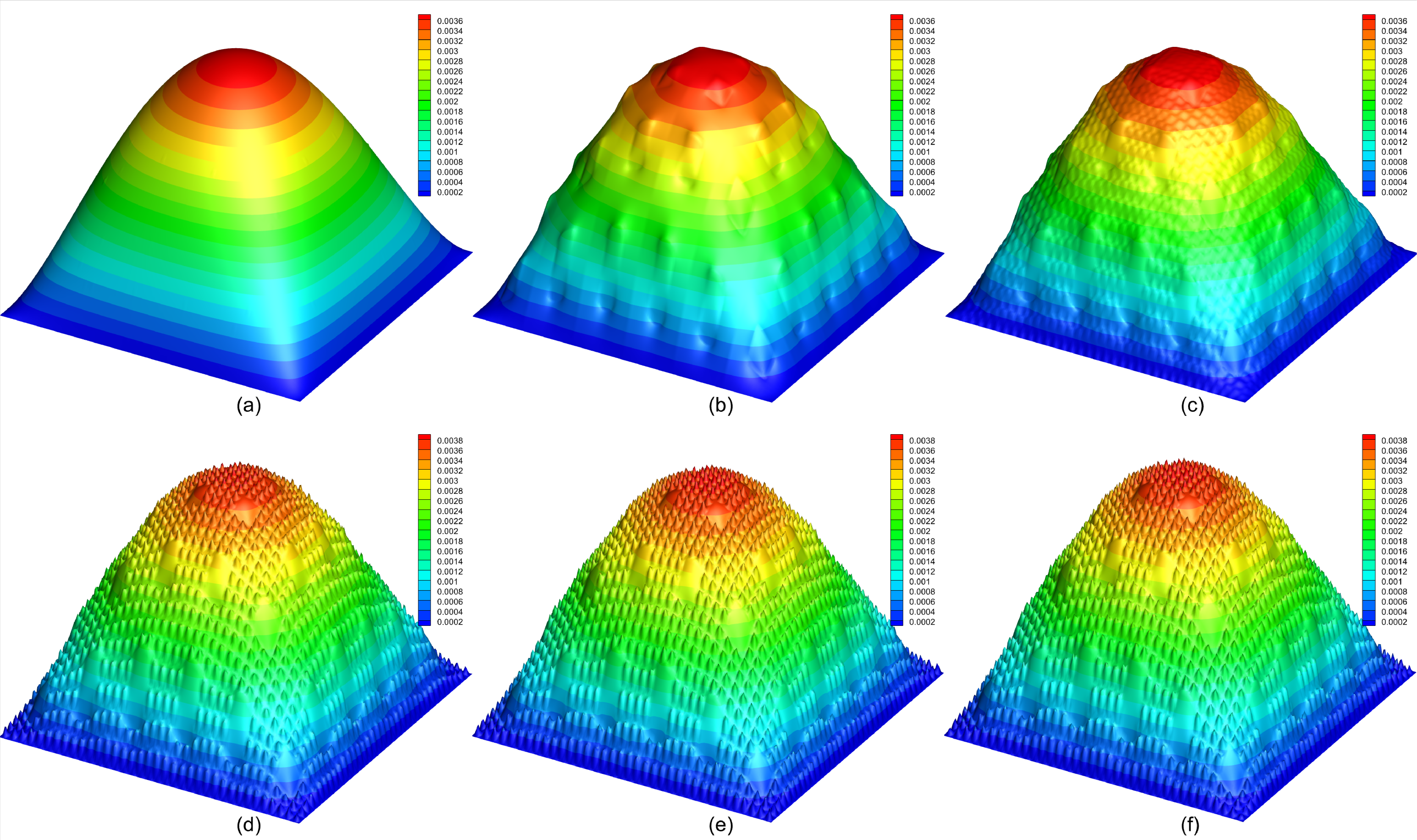}
  \caption{Temperature fields at $t=5$: (a) Macroscopic homogenized solution; (b) First-order two-scale method; (c) Lower-order three-scale method; (d) HOTS-FEM; (e) Reference (fine-scale FEM); (f) HOTS-PIRaNN}
  \label{fig:exp1_heatmap}
\end{figure}

Figure~\ref{fig:exp1_heatmap} compares the temperature fields obtained by the different methods at $t=5$.
The homogenized solution is a smooth macroscopic temperature field.
The first-order two-scale method and the lower-order three-scale method capture part of the mesoscopic features but fail to reproduce the microscopic oscillations, whereas HOTS-FEM and HOTS-PIRaNN agree closely with the fine-scale reference solution and recover the microscopic oscillations induced by the heterogeneous material.

Table~\ref{tab:exp1_errors} reports the average relative $L^2$ errors and $H^1$ semi-norm errors of the four methods over $I=[1,5]$.
The $L^2$ errors of all methods lie between $2.63\times10^{-2}$ and $2.87\times10^{-2}$, so the $L^2$ error alone does not clearly distinguish the approximation accuracy of the methods.
In contrast, the $H^1$ semi-norm error is more sensitive to the temperature gradient and the microscopic oscillations, and therefore more clearly reflects the contribution of the high-order correctors.
The $H^1$ semi-norm error of HOTS-PIRaNN is $9.02\times10^{-2}$, lower than the $1.02\times10^{-1}$ of HOTS-FEM and much lower than the $7.90\times10^{-1}$ of the first-order two-scale method and the $7.52\times10^{-1}$ of the lower-order three-scale method.

\begin{table}[t]
  \centering
  \footnotesize
  \caption{Average relative $L^2$ errors and $H^1$ semi-norm errors of the $6\times6$ problem.}
  \label{tab:exp1_errors}
  \begin{tabular}{@{}p{6.6cm}cc@{}}
    \toprule
    Method & $E_{L^2}$ & $E_{H^1}$ \\
    \midrule
    First-order two-scale homogenized method & $2.71\times10^{-2}$ & $7.90\times10^{-1}$ \\
    Lower-order three-scale method & $2.63\times10^{-2}$ & $7.52\times10^{-1}$ \\
    HOTS-FEM & $2.71\times10^{-2}$ & $1.02\times10^{-1}$ \\
    HOTS-PIRaNN & $2.87\times10^{-2}$ & $9.02\times10^{-2}$ \\
    \bottomrule
  \end{tabular}
\end{table}

\begin{figure}[t]
  \centering
  \includegraphics[width=\linewidth]{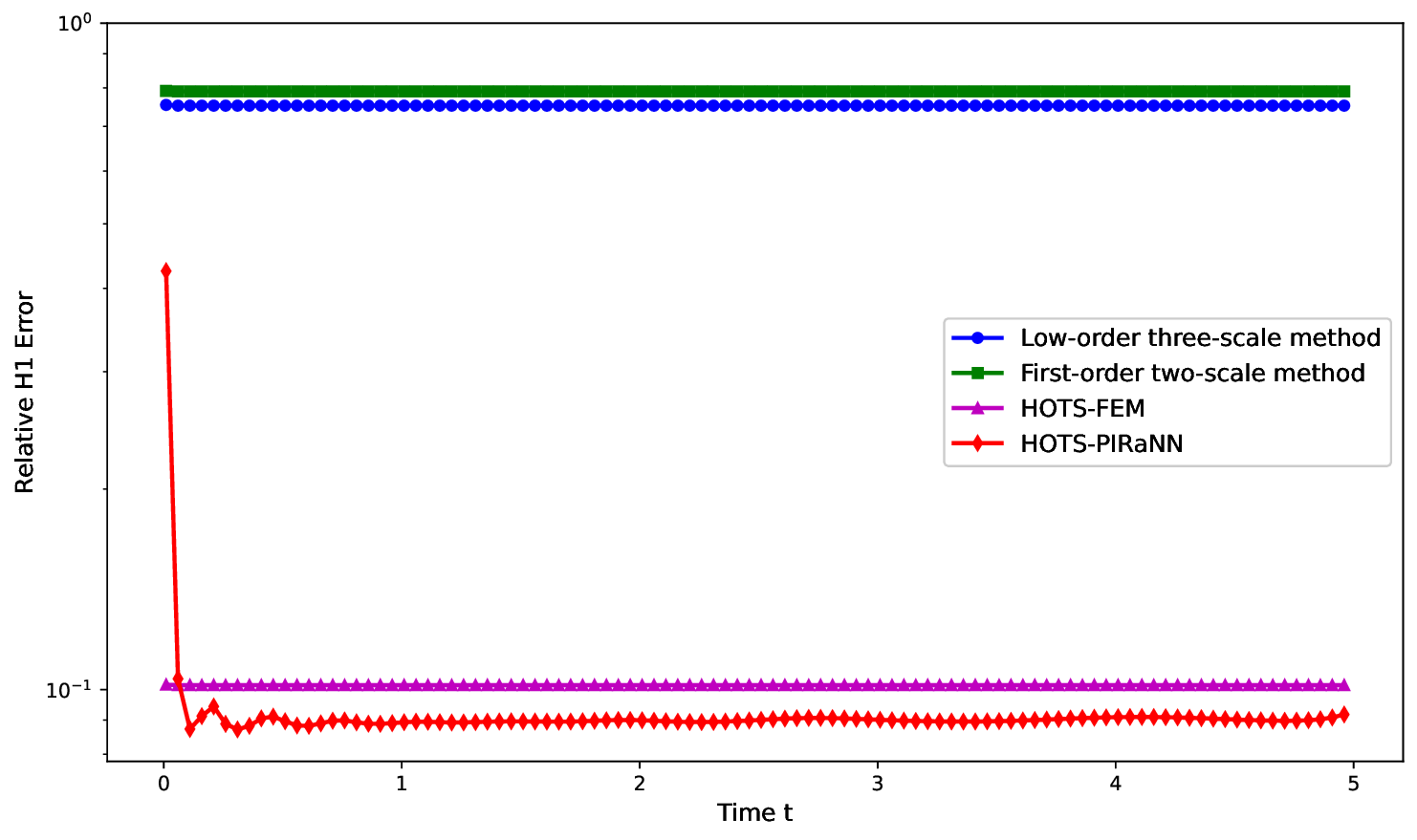}
  \caption{Relative $H^1$ semi-norm errors versus time on a logarithmic scale for the $6\times6$ problem: First-order two-scale method; Lower-order three-scale method; HOTS-FEM; HOTS-PIRaNN}
  \label{fig:exp1_h1}
\end{figure}

Figure~\ref{fig:exp1_h1} shows the relative $H^1$ semi-norm errors of the four methods versus time on a logarithmic scale.
The two HOTS methods remain clearly below the two lower-order methods throughout the stabilized interval, and HOTS-PIRaNN is slightly lower than HOTS-FEM after the errors stabilize.

These results show that HOTS-PIRaNN accurately approximates the macroscopic temperature field of the $6\times6$ three-scale problem and captures the local oscillations induced by the microscopic heterogeneity.

\FloatBarrier
\subsection{Example II: three-scale thermal simulation of 2D composite structure II}

  This example adopts another hierarchical layout in which the Mi-UC is embedded in the mesoscopic inclusion and the material parameters are adjusted, in order to examine the accuracy and robustness of HOTS-PIRaNN under the changed Me-UC configuration and to verify that the method is not restricted to the baseline case with the Mi-UC in the mesoscopic matrix.

  The computational domain contains $6\times6$ Me-UCs, with $\eps_1=1/6$ and $\eps_2=1/36$.
The initial condition, boundary conditions, volumetric heat source, and other computational settings are the same as those in Example I.
  The material parameters are adjusted to Material 1 ($a_1=100$), Material 2 ($a_2=1$), and Material 3 ($a_3=300$): the mesoscopic matrix is Material 3, and the Mi-UC, consisting of the Material 1 matrix and the Material 2 inclusion, is embedded in the mesoscopic inclusion.
Since the material parameters differ from those used in Example I, the microscopic and mesoscopic cell problems are recomputed here.
The reference solution is still computed by the fine-scale FEM on a mesh resolving both scales.

\begin{figure}[t]
  \centering
  \includegraphics[width=\linewidth]{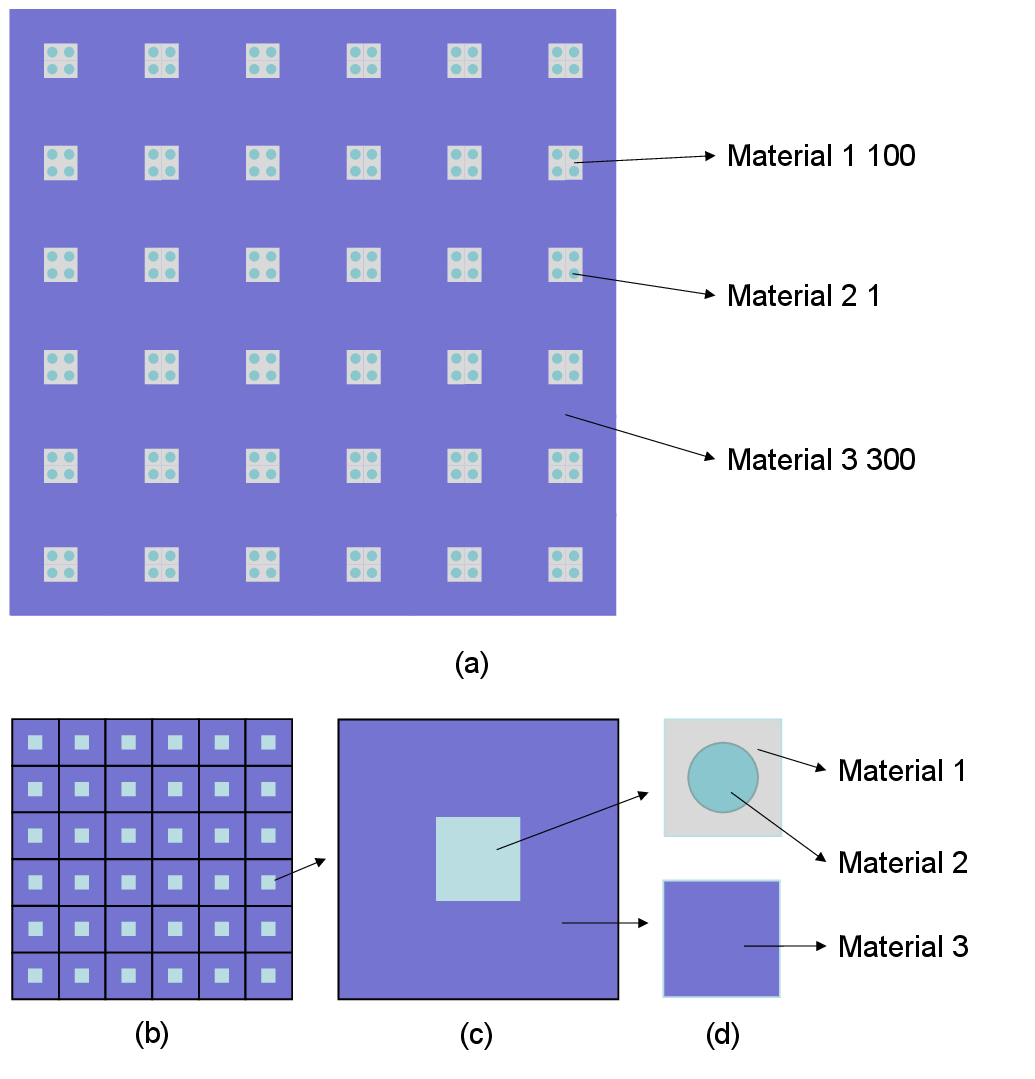}
  \caption{The $6\times6$ hierarchical structure with the microscopic cell in the mesoscopic inclusion: (a) multi-scale structure; (b) macroscopic domain with $6\times6$ mesoscopic cells; (c) mesoscopic cell $Y$ with a central square inclusion; (d) microscopic cell $Z$ in the mesoscopic inclusion, with Material 1 ($a_1=100$), Material 2 ($a_2=1$), and Material 3 ($a_3=300$)}
  \label{fig:exp2_structure}
\end{figure}

  Figure~\ref{fig:exp2_structure} shows the structure of the problem, including the macroscopic $6\times6$ region, the Me-UC, and the Mi-UC in the mesoscopic inclusion.

\begin{figure}[t]
  \centering
  \includegraphics[width=\linewidth,keepaspectratio]{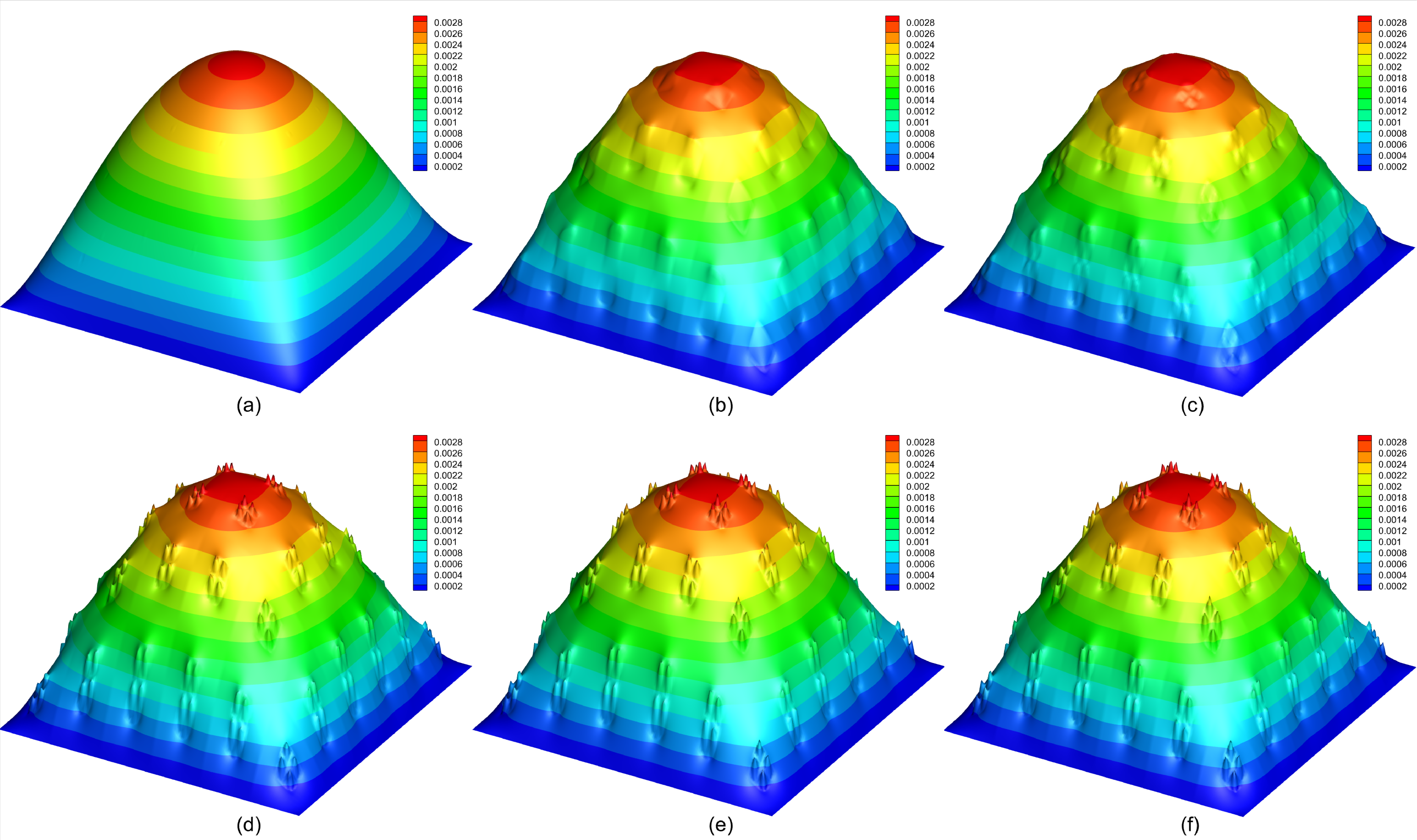}
  \caption{Temperature fields at $t=5$: (a) Macroscopic homogenized solution; (b) First-order two-scale method; (c) Lower-order three-scale method; (d) HOTS-FEM; (e) Reference (fine-scale FEM); (f) HOTS-PIRaNN}
  \label{fig:exp2_heatmap}
\end{figure}

Figure~\ref{fig:exp2_heatmap} compares the temperature fields at $t=5$.
The homogenized solution is a smooth field reflecting only the macroscopic trend.
The lower-order methods capture part of the mesoscopic features but fail to reproduce the microscopic oscillations, whereas HOTS-FEM and HOTS-PIRaNN agree closely with the reference solution and recover the microscopic oscillations.

Table~\ref{tab:exp2_errors} reports the average relative $L^2$ errors and $H^1$ semi-norm errors of the four methods over $I=[1,5]$.
In terms of the $L^2$ error, the two high-order methods are slightly lower than the lower-order methods, whereas the $H^1$ semi-norm error exhibits more pronounced differences among the methods.
The $H^1$ semi-norm error of HOTS-PIRaNN is $5.23\times10^{-2}$, lower than the $7.76\times10^{-2}$ of HOTS-FEM and much lower than those of the two lower-order methods.
  Compared with Example I, the errors of all methods are lower in this configuration, because fewer Mi-UCs are embedded in the present structure and the microscopic oscillations are consequently weaker.
In contrast to Example I, where the $L^2$ errors of the high-order and lower-order methods are comparable, the high-order methods attain slightly lower $L^2$ errors here, which can be attributed to the reduced microscopic oscillations as well.

\begin{table}[t]
  \centering
  \footnotesize
  \caption{Average relative $L^2$ errors and $H^1$ semi-norm errors of the $6\times6$ problem with the microscopic cell in the mesoscopic inclusion.}
  \label{tab:exp2_errors}
  \begin{tabular}{@{}p{6.6cm}cc@{}}
    \toprule
    Method & $E_{L^2}$ & $E_{H^1}$ \\
    \midrule
    First-order two-scale homogenized method & $9.56\times10^{-3}$ & $4.89\times10^{-1}$ \\
    Lower-order three-scale method & $9.57\times10^{-3}$ & $4.46\times10^{-1}$ \\
    HOTS-FEM & $6.21\times10^{-3}$ & $7.76\times10^{-2}$ \\
    HOTS-PIRaNN & $5.96\times10^{-3}$ & $5.23\times10^{-2}$ \\
    \bottomrule
  \end{tabular}
\end{table}

\begin{figure}[t]
  \centering
  \includegraphics[width=\linewidth]{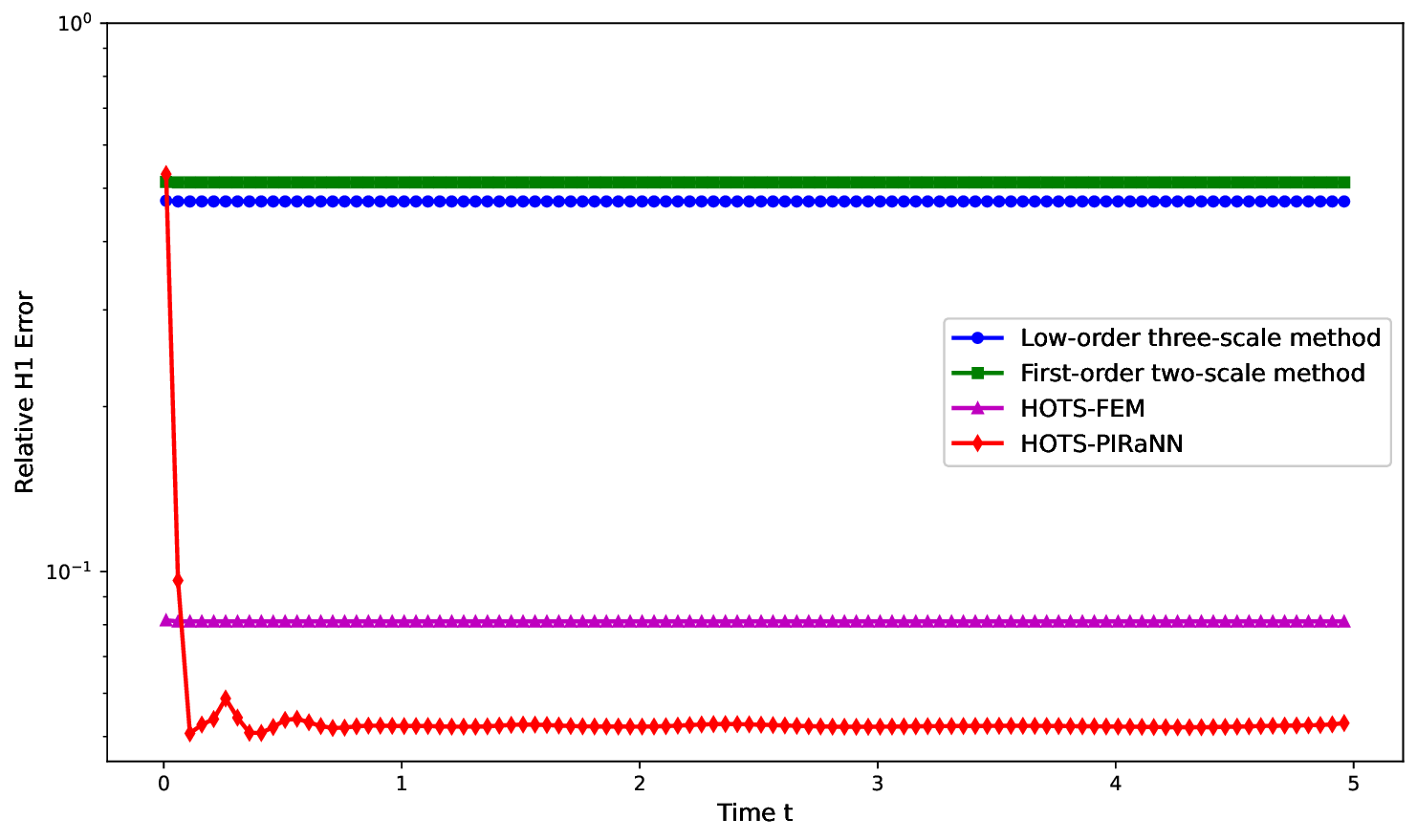}
  \caption{Relative $H^1$ semi-norm errors versus time on a logarithmic scale for the $6\times6$ problem with the microscopic cell in the mesoscopic inclusion: First-order two-scale method; Lower-order three-scale method; HOTS-FEM; HOTS-PIRaNN}
  \label{fig:exp2_h1}
\end{figure}

Figure~\ref{fig:exp2_h1} shows the relative $H^1$ semi-norm errors of the four methods versus time on a logarithmic scale.
The $H^1$ semi-norm error of HOTS-PIRaNN enters a stable regime within a short time and remains below that of HOTS-FEM after stabilization, and both high-order methods stay clearly below the two lower-order methods.

  These results confirm that HOTS-PIRaNN maintains reliable accuracy when the cell configuration is changed, showing that the method can adapt to changes in the Me-UC structure.

\FloatBarrier
\subsection{Example III: numerical accuracy and robustness validation}

This example first examines how the computational cost changes when the numbers of Me-UCs and Mi-UCs in the macroscopic region increase simultaneously, and demonstrates the advantages of the offline-online decomposition and the space-time PIRaNN solver.
The $9\times9$ problem and the $6\times6$ problem share the same standard periodic unit cells, so all cell problems and homogenized coefficients are identical and the offline results obtained in Example I can be reused directly.
The total time without reuse is also reported to show that increasing the number of cells by itself introduces almost no additional cost.

\begin{figure}[t]
  \centering
  \includegraphics[width=\linewidth]{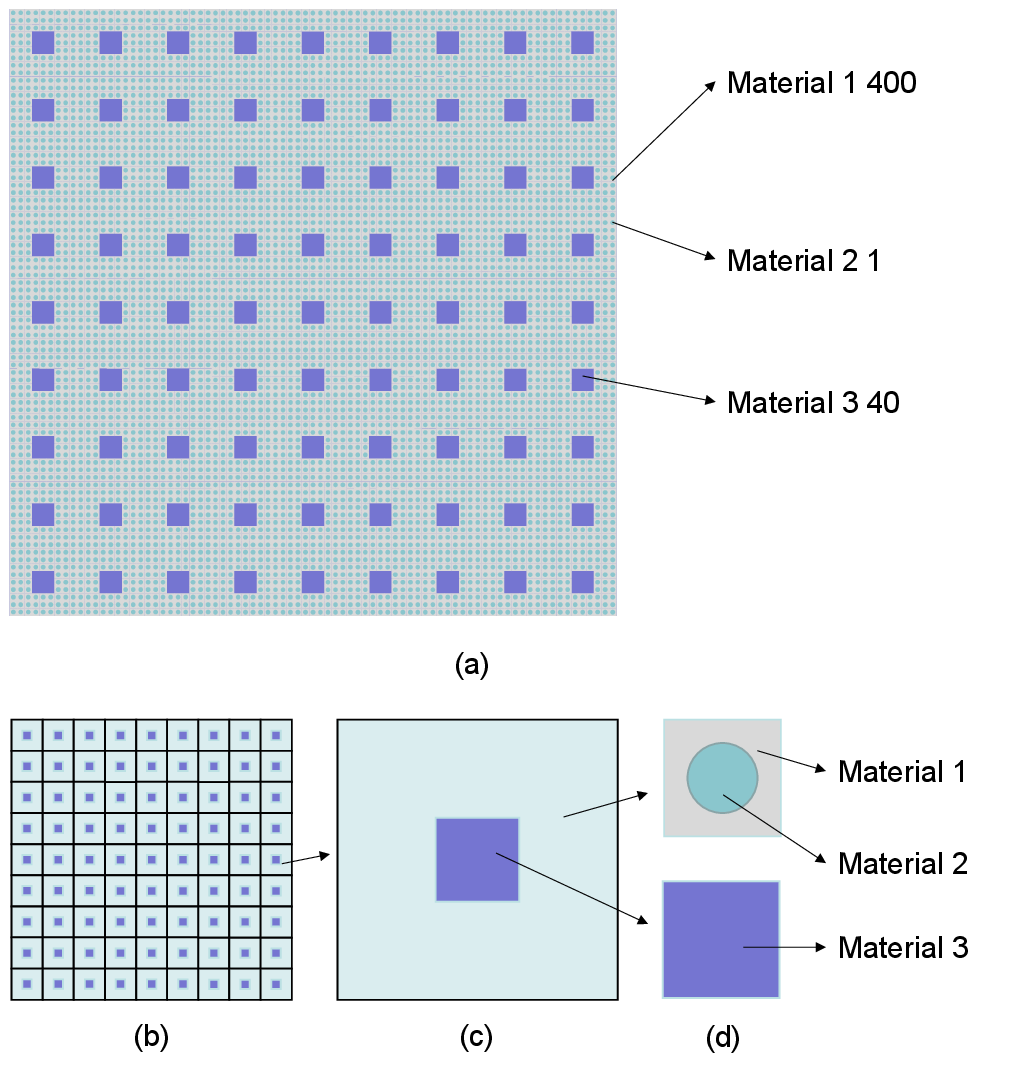}
  \caption{The $9\times9$ hierarchical structure: (a) multi-scale structure; (b) macroscopic domain with $9\times9$ mesoscopic cells; (c) mesoscopic cell $Y$ with a central square inclusion; (d) microscopic cell $Z$ in the mesoscopic matrix and the homogeneous mesoscopic inclusion, with Material 1 ($a_1=400$), Material 2 ($a_2=1$), and Material 3 ($a_3=40$)}
  \label{fig:exp3_9x9_structure}
\end{figure}

After the number of periodic unit cells is increased, the computational domain contains $9\times9$ Me-UCs, with $\eps_1=1/9$ and $\eps_2=1/81$.
The initial condition, boundary conditions, volumetric heat source, and other computational settings are the same as those in Example I.
The material phases are the same as in Example I: Material 1 (microscopic matrix) with $a_1=400$, Material 2 (microscopic inclusion) with $a_2=1$, and Material 3 (mesoscopic inclusion) with $a_3=40$.
The Mi-UC is located in the mesoscopic matrix, and the reference solution is computed by the fine-scale FEM on a mesh resolving both scales.
Figure~\ref{fig:exp3_9x9_structure} shows the three-scale structure of the $9\times9$ problem.

\begin{figure}[t]
  \centering
  \includegraphics[width=\linewidth]{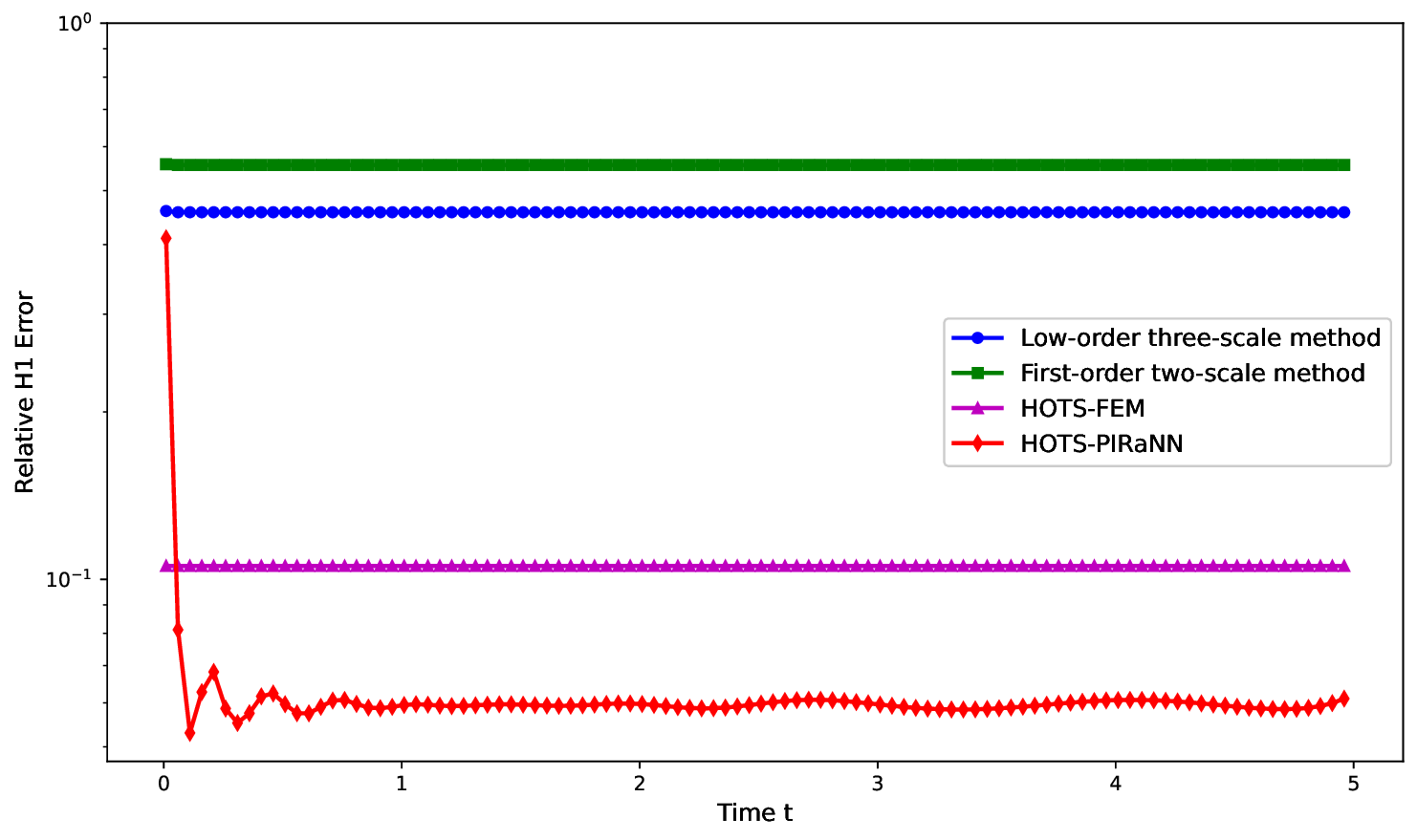}
  \caption{Relative $H^1$ semi-norm errors versus time on a logarithmic scale for the $9\times9$ problem: First-order two-scale method; Lower-order three-scale method; HOTS-FEM; HOTS-PIRaNN}
  \label{fig:exp3_9x9_h1}
\end{figure}

Figure~\ref{fig:exp3_9x9_h1} shows the relative $H^1$ semi-norm errors of the four methods versus time on a logarithmic scale.
The $H^1$ semi-norm error of HOTS-PIRaNN enters a stable regime within a short time and, after stabilization, remains below that of HOTS-FEM throughout the interval, while the errors of both high-order methods stay clearly below those of the two lower-order methods.
Table~\ref{tab:exp3_9x9_errors} reports the average relative $L^2$ errors and $H^1$ semi-norm errors over $I=[1,5]$.
As in Example I, the $L^2$ error does not clearly distinguish the four methods, whereas the $H^1$ semi-norm error is more discriminative: the average $H^1$ semi-norm error of HOTS-PIRaNN is $5.95\times10^{-2}$, lower than the $1.06\times10^{-1}$ of HOTS-FEM and much lower than those of the two lower-order methods.
The $H^1$ semi-norm error of HOTS-PIRaNN decreases from $9.02\times10^{-2}$ on the $6\times6$ problem to $5.95\times10^{-2}$ on the $9\times9$ problem.
This indicates that its gradient approximation remains accurate as the microscopic scale becomes finer.

\begin{table}[t]
  \centering
  \footnotesize
  \caption{Average relative $L^2$ errors and $H^1$ semi-norm errors of the $9\times9$ problem.}
  \label{tab:exp3_9x9_errors}
  \begin{tabular}{@{}p{6.6cm}cc@{}}
    \toprule
    Method & $E_{L^2}$ & $E_{H^1}$ \\
    \midrule
    First-order two-scale homogenized method & $2.05\times10^{-2}$ & $5.56\times10^{-1}$ \\
    Lower-order three-scale method & $2.02\times10^{-2}$ & $4.57\times10^{-1}$ \\
    HOTS-FEM & $2.14\times10^{-2}$ & $1.06\times10^{-1}$ \\
    HOTS-PIRaNN & $2.33\times10^{-2}$ & $5.95\times10^{-2}$ \\
    \bottomrule
  \end{tabular}
\end{table}

The computational costs are summarized in Table~\ref{tab:exp3_efficiency}.
The total time of the fine-scale FEM increases from 1482.1~s for the $6\times6$ problem to 3493.3~s for the $9\times9$ problem, a factor of about 2.4; the total time of HOTS-FEM increases from 1321.6~s to 2695.5~s, a factor of about 2.0; whereas the total time of HOTS-PIRaNN is 1373.4~s and 1366.1~s, respectively, and is essentially independent of the number of cells.
The lower growth rate of HOTS-FEM compared with the fine-scale FEM is expected, since HOTS-FEM also solves the cell problems and the homogenized problem instead of discretizing the whole fine-scale domain.
In the $6\times6$ problem, both the fine-scale FEM and HOTS-FEM benefit from mature finite-element solvers, and their computational efficiency is close to that of HOTS-PIRaNN; as the number of cells increases, their costs grow rapidly while the cost of HOTS-PIRaNN remains essentially unchanged, so that the complexity advantage of the proposed method becomes evident.
This near invariance follows from the following aspects.
First, the cell problems are solved on the fixed standard periodic unit cells, so the offline stage is independent of the number of cells in the macroscopic region.
Second, the macroscopic homogenized problem is solved directly by the space-time PIRaNN over the full space-time cylinder $\Omega\times(0,T]$, without step-by-step time marching.
Third, the online assembly is mesh-free and evaluates the assembled temperature field at sampling points of the macroscopic domain without resolving the individual cells, so its complexity does not scale with the total number of cells.

\begin{table}[t]
  \centering
  \footnotesize
  \caption{Computational cost (in seconds) of the $6\times6$ and $9\times9$ problems; the offline and online times are given for the $9\times9$ problem.}
  \label{tab:exp3_efficiency}
  \begin{tabular}{@{}p{3.6cm}cccc@{}}
    \toprule
    Method & Total ($6\times6$) & Total ($9\times9$) & Offline & Online \\
    \midrule
    Fine-scale FEM & 1482.1~s & 3493.3~s & -- & -- \\
    HOTS-FEM & 1321.6~s & 2695.5~s & 18.1~s & 2677.4~s \\
    HOTS-PIRaNN & 1373.4~s & 1366.1~s & 899.2~s & 466.9~s \\
    \bottomrule
  \end{tabular}
\end{table}

Furthermore, since the two problems share the same periodic cell structure, the offline results completed in Example I can be reused directly in the present example within the offline-online separation framework.
In this case, the $9\times9$ problem only requires the online stage, with a total time of about 467~s, which is about $34\%$ of the complete procedure (1366.1~s).
It should be noted that HOTS-FEM can also reuse the cell results; however, its computational cost is mainly dominated by the online stage, so the efficiency gain from reuse is less pronounced than that of HOTS-PIRaNN.
For repeated heat conduction simulations in a specific scenario, this offline-reuse feature can substantially reduce the computational cost.

The timing results show that the computational cost of HOTS-PIRaNN is almost independent of the total number of periodic cells in the macroscopic domain and exhibits good scalability; when the cell structure is unchanged and the offline results can be reused, the cost of an additional problem reduces to the online macroscopic solve and field evaluation.

Having examined the scaling behavior under unchanged material parameters, we next retain the $6\times6$ cell layout of Example I and vary only the material parameters in order to examine the robustness of HOTS-PIRaNN when these parameters change substantially.
The cell layout is shown in Figure~\ref{fig:exp1_structure}.

The computational domain contains $6\times6$ Me-UCs, with $\eps_1=1/6$ and $\eps_2=1/36$.
The remaining settings are those of Example I, and the Mi-UC is located in the mesoscopic matrix as in Example I.
The values $a_1$, $a_2$, and $a_3$ denote the conductivities of Material 1 (microscopic matrix), Material 2 (microscopic inclusion), and Material 3 (mesoscopic inclusion), respectively.
Table~\ref{tab:exp3_material_errors} reports the average relative $L^2$ errors and $H^1$ semi-norm errors of HOTS-PIRaNN for the four parameter sets.

\begin{table}[t]
  \centering
  \footnotesize
  \caption{Average relative $L^2$ errors and $H^1$ semi-norm errors of HOTS-PIRaNN for different material parameter sets.}
  \label{tab:exp3_material_errors}
  \begin{tabular}{@{}lccccc@{}}
    \toprule
    Set & $a_1$ & $a_2$ & $a_3$ & $E_{L^2}$ & $E_{H^1}$ \\
    \midrule
    Set 0 (baseline) & 400 & 1 & 40 & $2.87\times10^{-2}$ & $9.02\times10^{-2}$ \\
    Set 1 & 400 & 0.1 & 40 & $2.79\times10^{-2}$ & $8.02\times10^{-2}$ \\
    Set 2 & 1000 & 1 & 100 & $2.83\times10^{-2}$ & $8.42\times10^{-2}$ \\
    Set 3 & $10^4$ & 1 & 2000 & $3.41\times10^{-2}$ & $7.66\times10^{-2}$ \\
    \bottomrule
  \end{tabular}
\end{table}

For the four parameter sets, all errors are averaged over the stabilized interval $I=[1,5]$, consistent with the previous examples.
The average $L^2$ error ranges between $2.79\times10^{-2}$ and $3.41\times10^{-2}$, and the average $H^1$ semi-norm error between $7.66\times10^{-2}$ and $9.02\times10^{-2}$.
Although the largest conductivity ratio varies from $4\times10^2$ to $10^4$ across the four parameter sets, the errors remain in the same order of magnitude.
These small, non-monotonic variations arise from changes in the oscillation amplitude and interface-gradient characteristics of the temperature field under different material configurations, rather than from a numerical deterioration of the method.
In particular, at the ultra-high conductivity ratio of $10^4$, the errors remain at a comparable level, which is consistent with the advantage of the integral weak form in handling discontinuous high-contrast coefficients.
Taken together, the results of this example show that the computational cost is almost independent of the total number of periodic cells and that the numerical accuracy remains stable under substantial variations of the material parameters, confirming the scalability and robustness of HOTS-PIRaNN.

\FloatBarrier
\subsection{Example IV: application for thermal simulation of 3D composite structure}

\begin{figure}[t]
  \centering
  \includegraphics[width=\linewidth]{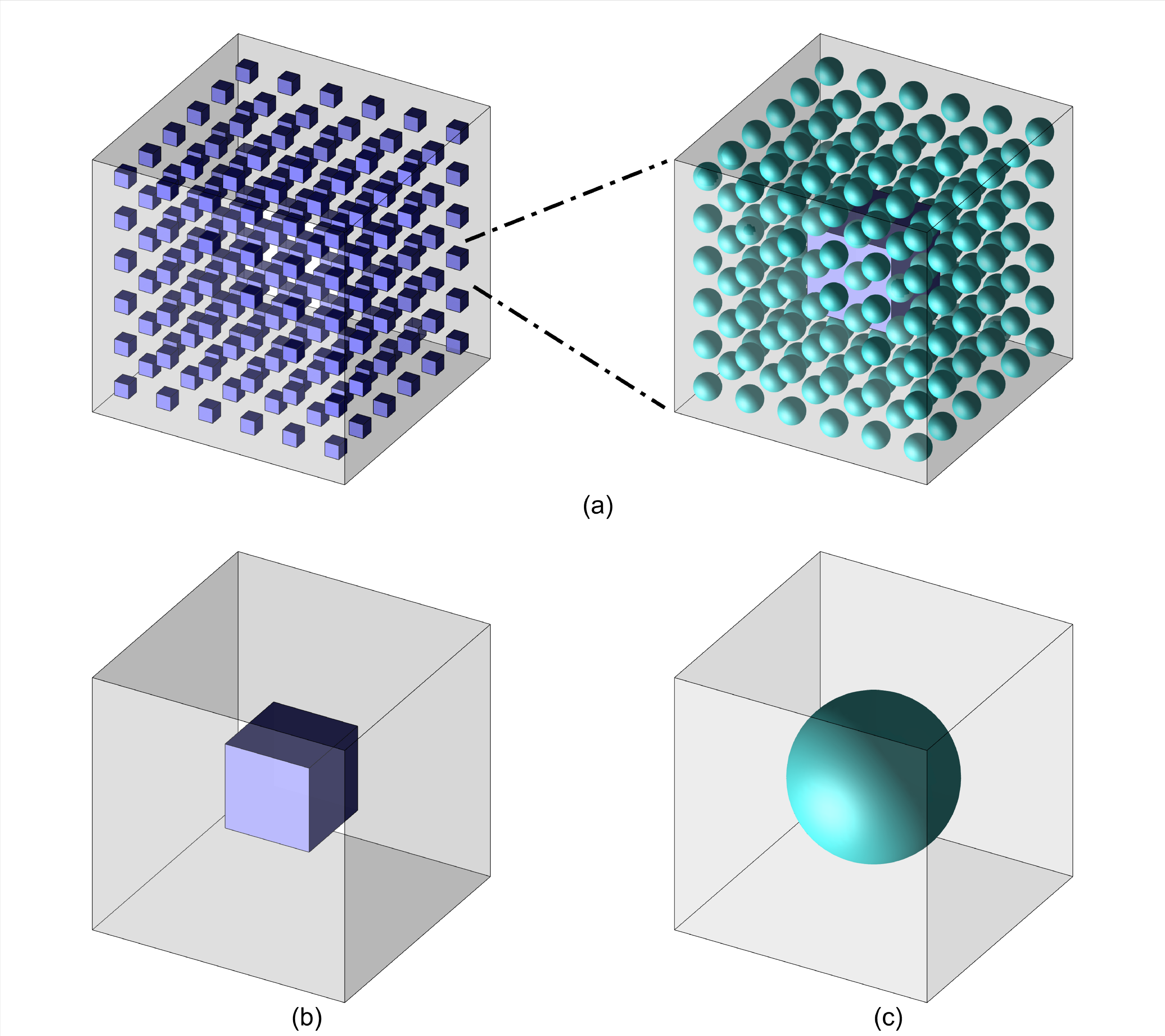}
  \caption{The three-dimensional three-scale structure: (a) macroscopic domain with the periodic arrangement of mesoscopic cells; (b) mesoscopic cell with a central cubic inclusion; (c) microscopic cell with a spherical inclusion}
  \label{fig:exp4_structure}
\end{figure}

This example applies HOTS-PIRaNN to a three-dimensional three-scale composite structure in order to examine its multi-scale temperature-field approximation in the three-dimensional setting.
  The computational domain contains $6\times6\times6$ Me-UCs, with $\eps_1=1/6$ and $\eps_2=1/36$.
The initial condition, boundary conditions, and volumetric heat source are the same as in the preceding examples: zero initial temperature, homogeneous Dirichlet boundary conditions on the entire boundary, and $f\equiv 10$.
  The Mi-UC is located in the mesoscopic matrix, and the mesoscopic inclusion is homogeneous.
The conductivities of the microscopic matrix, microscopic inclusion, and mesoscopic inclusion are $a_1=400$, $a_2=1$, and $a_3=40$, respectively.
The three-dimensional three-scale structure is shown in Figure~\ref{fig:exp4_structure}.

  The three-dimensional structure contains $36^3=46656$ Mi-UCs.
An extremely fine mesh would therefore be required for a direct finite element discretization, making the three-dimensional reference finite element solution difficult to obtain under the available computational resources.
Consequently, this example does not include a reference-based relative-error comparison and instead focuses on the temperature field computed by HOTS-PIRaNN in the three-dimensional domain.

\begin{figure}[t]
  \centering
  \includegraphics[width=\linewidth,keepaspectratio]{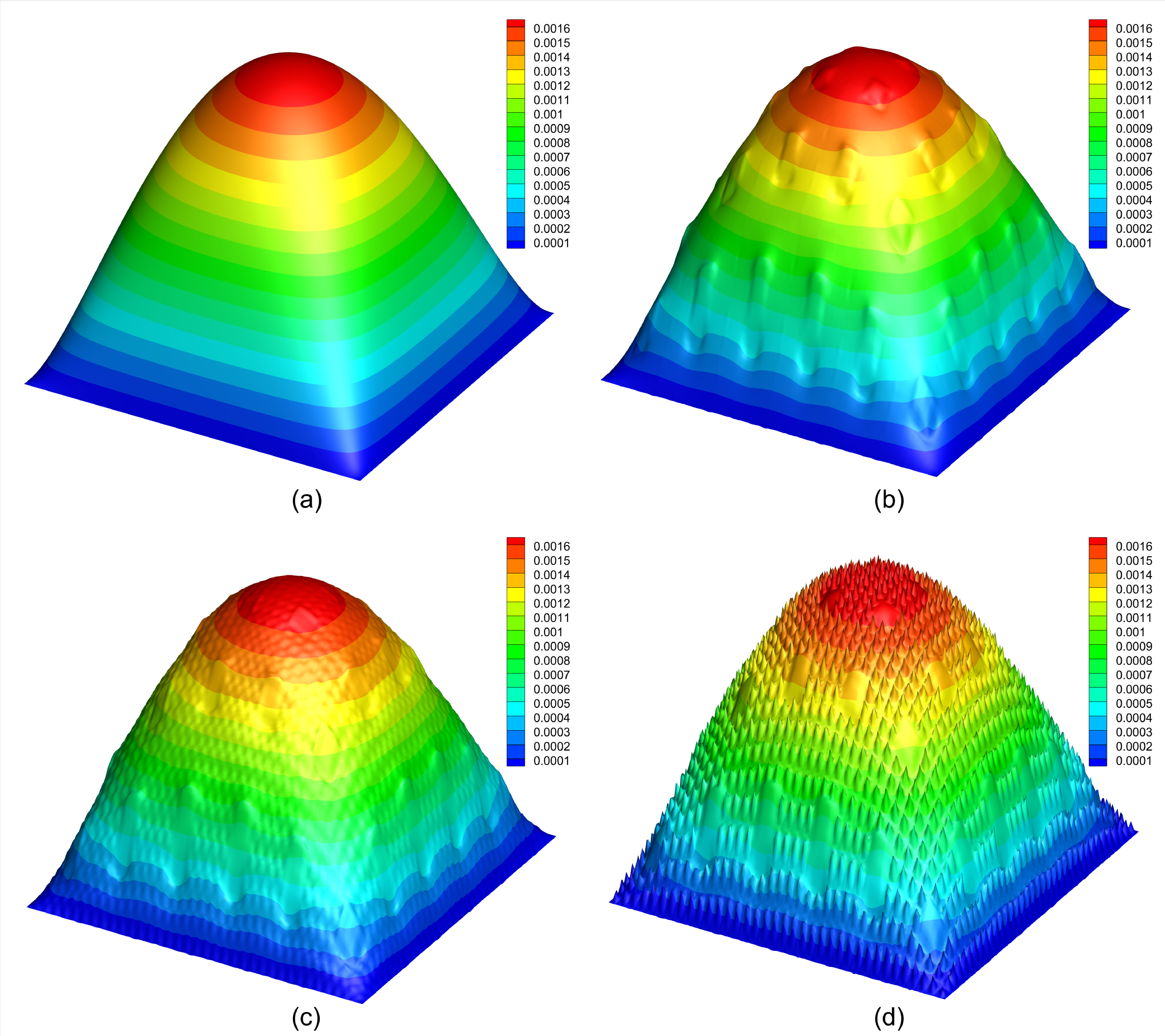}
  \caption{Temperature fields at $t=1.0$ on the plane $x_3=0.4$: (a) Macroscopic homogenized solution; (b) First-order two-scale method; (c) Lower-order three-scale method; (d) HOTS-PIRaNN}
  \label{fig:exp4_heatmap}
\end{figure}

Figure~\ref{fig:exp4_heatmap} compares the temperature fields at $t=1.0$ on the plane $x_3=0.4$.
The homogenized solution is smooth and reflects only the macroscopic temperature distribution.
The first-order two-scale homogenized solution begins to reveal mesoscopic variations, whereas the lower-order three-scale solution contains more local-scale information but does not fully capture the fine-scale oscillations.
HOTS-PIRaNN, in contrast, preserves the overall macroscopic temperature trend while capturing clear microscopic oscillations.
These features are consistent with those observed in the two-dimensional examples.

\begin{figure}[t]
  \centering
  \includegraphics[width=\linewidth]{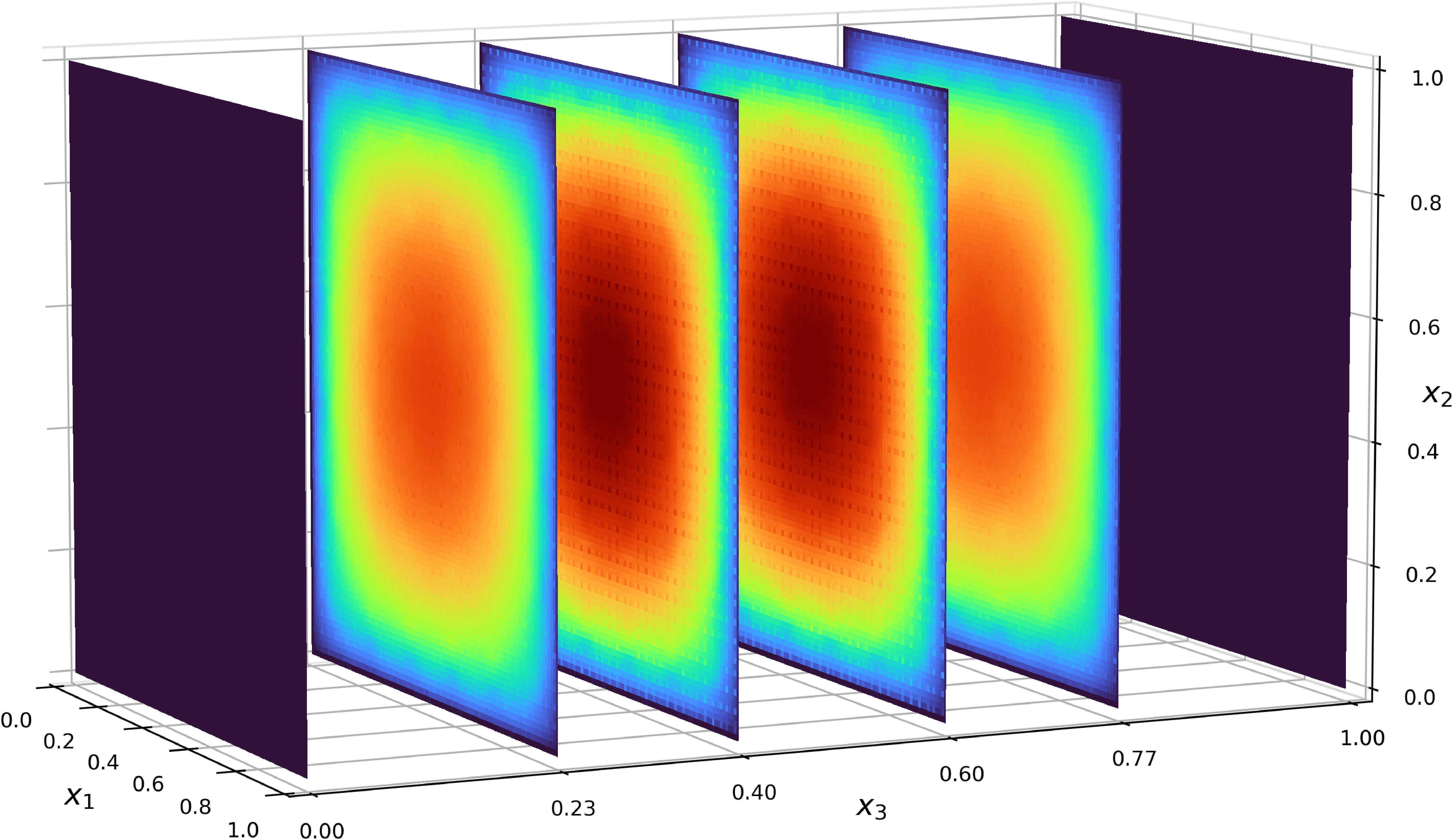}
  \caption{Temperature field of HOTS-PIRaNN at $t=1.0$ on several cross-sections perpendicular to the $x_3$-axis}
  \label{fig:exp4_slices}
\end{figure}

Figure~\ref{fig:exp4_slices} further shows the temperature fields at $t=1.0$ on several cross-sections perpendicular to the $x_3$-axis.
The temperature field varies continuously along $x_3$ and decays near $x_3=0$ and $x_3=1$, while reaching higher values in the central region.
The multi-scale oscillations remain visible within each cross-section.
These cross-sections illustrate the spatial variation of the three-dimensional temperature field along the $x_3$-direction.

These results show that HOTS-PIRaNN captures both the macroscopic temperature distribution and the fine-scale temperature oscillations in the three-dimensional three-scale structure, with multi-scale features consistent with those observed in the two-dimensional examples.
Taken together, the four examples demonstrate the accuracy, computational efficiency, and robustness of HOTS-PIRaNN for multi-scale heat conduction in composite materials, as well as its applicability to both two- and three-dimensional three-scale structures.

\FloatBarrier
\section{Conclusions and outlook}
\label{sec:conclusion}
Hierarchical heterogeneous structures are widely used in aviation, aerospace, integrated circuits, and other engineering fields. Efficient and accurate multi-scale methods are therefore of practical and theoretical importance for cross-scale thermal simulation across the macro-, meso-, and micro-scales.

This paper proposes a high-order three-scale physics-informed randomized neural network (HOTS-PIRaNN) method for efficiently solving complex multi-scale heat transfer problems of hierarchically composite structures with strongly discontinuous and high-contrast material parameters, which alleviates the prohibitive computational cost and the frequency-principle bottleneck in multi-scale neural network-based simulation. The main contributions of this paper are threefold: to derive new physical constraints based on the macro-meso-micro correlated high-order three-scale representation, to establish high-accuracy integral-form PIRaNN for mesoscopic and microscopic physical constraints and efficient differential-form PIRaNN for macroscopic physical constraints, and to provide an explicit error estimate for the proposed HOTS-PIRaNN method under the stated assumptions. The developed method inherits the high-accuracy and model-reduction advantages of the high-order three-scale approach and retains the mesh-free, optimization-free, high-efficiency, and spatiotemporal advantages of randomized neural networks. The numerical results show that the proposed HOTS-PIRaNN method possesses several advantages: (i) compared with the finite element method and traditional multi-scale methods, it achieves high-accuracy mesh-free computation for multi-scale heat simulation, and in particular accurately reconstructs the microscopic oscillation behavior of composite structures; (ii) it provides an efficient spatiotemporal capability for time-dependent multi-scale problems, which is competitive with traditional numerical approaches; (iii) for large-scale heat simulation with high-contrast material parameters, it maintains advanced efficiency, numerical accuracy, and robustness without increasing computational complexity. These computational advantages are of promising application potential for practical engineering simulation.

Future research on the developed method is still needed from multiple perspectives. The primary direction is to extend the HOTS-PIRaNN framework to multi-physics coupling problems of three-scale composite structures. Another valuable direction is to exploit the parallel advantages of randomized neural networks to further improve computational efficiency. In addition, this HOTS-PIRaNN framework can be extended to nonlinear multi-scale problems and random multi-scale problems. New numerical techniques need to be introduced into the HOTS-PIRaNN framework.
\section*{Acknowledgements}
The authors gratefully acknowledge the support of the National Natural Science Foundation of China (No.\hspace{1mm}12471387), Natural Science Basic Research Program of Shaanxi (No.\hspace{1mm}2026JC-YXQN-017), Fundamental Research Funds for the Central Universities (No.\hspace{1mm}QTZX25082), Xidian University Specially Funded Project for Interdisciplinary Exploration (No.\hspace{1mm}TZJH2024008), Innovation Capability Support Program of Shaanxi Province (No.\hspace{1mm}2024RS-CXTD-88), and also supported by the High-Performance Computing Platform of Xidian University.

\bibliographystyle{plain}
\bibliography{paper-revise}

\end{document}